\documentclass[preprint,11pt,a4paper,nonatbib,nopreprintline]{elsarticle}
\usepackage[T1]{fontenc}
\usepackage{lmodern}
\usepackage[margin=27mm,headheight=15pt]{geometry}

\usepackage{amsmath,amssymb,amsthm}
\usepackage{tikz-cd}
\usepackage{fancyhdr,needspace}
\usepackage[hidelinks,hyperfootnotes=false]{hyperref}
\newcommand{\dcate}[1]{\ensuremath{\text{-}\mathsf{#1}}}
\DeclareRobustCommand{\modu}[1]{\ensuremath{#1\dcate{mod}}}
\DeclareRobustCommand{\Modu}[1]{\ensuremath{#1\dcate{Mod}}}
\DeclareRobustCommand{\opp}{^{\mathrm{op}}}
\newcommand{\identity}{\ensuremath{\mathrm{Id}}}
\newcommand{\Dual}{\mathrm{D}}
\DeclareMathOperator{\pd}{pdim}

\DeclareMathOperator{\gd}{gldim}
\DeclareMathOperator{\fd}{fin.dim}
\DeclareMathOperator{\Fd}{Fin.dim}
\DeclareMathOperator{\Hom}{Hom}
\DeclareMathOperator{\End}{End}
\DeclareMathOperator{\Ext}{Ext}
\DeclareMathOperator{\Tor}{Tor}
\DeclareMathOperator{\ann}{ann}
\DeclareMathOperator{\rad}{rad}
\DeclareMathOperator{\rank}{rank}

\DeclareMathOperator{\add}{add}
\DeclareMathOperator{\Coker}{Coker}
\DeclareMathOperator{\Ker}{Ker}
\DeclareMathOperator{\Image}{Im}
\newtheorem{theorem}{Theorem}[section]
\newtheorem{proposition}[theorem]{Proposition}
\newtheorem{lemma}[theorem]{Lemma}
\newtheorem{definition}[theorem]{Definition}

\theoremstyle{definition}
\newtheorem{example}[theorem]{Example}
\theoremstyle{remark}
\newtheorem{remark}[theorem]{Remark}

\numberwithin{equation}{section}
\hypersetup{pdftitle={Finitistic dimensions of affine cellular Artin algebras},pdfauthor={Liang Chen, Zhenxian Chen, Yongyi Wen, Weiheng Xia}}
\begin{document}
\begin{frontmatter}
\title{Finitistic dimensions of affine cellular Artin algebras}
\author{Liang Chen}
\ead{2210501003@cnu.edu.cn}
\author{Zhenxian Chen\corref{corresponding}}
\ead{czx18366459216@163.com}
\author{Yongyi Wen}
\ead{2240501002@cnu.edu.cn}
\author{Weiheng Xia}
\ead{xia.weiheng@qq.com}
\address{School of Mathematical Sciences, Capital Normal University, 100048 Beijing, China}
\cortext[corresponding]{Corresponding author.}
\begin{abstract}
Let $R$ be a commutative artinian ring and let $A$ be an affine cellular
Artin $R$-algebra. We prove that the left and right big
finitistic dimensions of $A$ coincide and are bounded above by
$2\min\{s,m\}-2$, where $s$ is the number of isomorphism classes of simple
left $A$-modules and $m$ is the length of an affine cell chain.
Taking $m$ to be the minimum length of an affine cell chain, we construct
examples with $s<m$, $s=m$ and $s>m$. In these examples the little and big
finitistic dimensions both attain $2s-2$ when $s\le m$ and $2m-2$ when $m<s$.
\end{abstract}
\end{frontmatter}

\tableofcontents

\section{Introduction}

Koenig and Xi proved that a cellular algebra over a field has finite global
dimension precisely when it is quasi-hereditary \cite[Theorem~1.1]{KoenigXiQuasi}.
In that case a heredity chain of length $m$ gives the upper bound $2m-2$
for the global dimension \cite[Statement~9]{DlabRingel}. Xi proved that
if the algebra has infinite global dimension, then at least one of its cell
modules has simple top and infinite projective dimension
\cite[Lemma~5.3(1) and Proposition~5.4]{XiStratified}.
Does the cell chain still give a uniform bound on the finite projective
dimensions of modules? We answer this question for affine cellular Artin algebras.

Let $R$ be a commutative artinian ring and let $A$ be an Artin $R$-algebra.
Write $\Modu{A}$
for the category of all left $A$-modules and $\modu{A}$ for its full
subcategory of finitely generated modules. The big finitistic dimension is
\[
 \Fd(A):=\sup\{\,\pd_A(M)\mid M\in\Modu{A},\ \pd_A(M)<\infty\,\}.
\]
The little finitistic dimension $\fd(A)$ is the same supremum taken over
$\modu{A}$. In 1960, Bass recorded two questions of Rosenberg and Zelinsky
\cite[p.~487]{Bass}. Are the two dimensions equal? Is the little finitistic dimension finite?
Zimmermann Huisgen showed that for every integer $n\ge2$ there is a
finite-dimensional monomial algebra with little finitistic dimension $n$
and big finitistic dimension $n+1$ \cite{ZHFirst}.
The little finitistic dimension conjecture asked whether $\fd(A)$ is finite
for every Artin algebra $A$. The preprint \cite[Theorem~1.1]{InfiniteLittle}
constructs a finite-dimensional complex algebra admitting finitely generated
modules of arbitrarily large finite projective dimension. Over every field
there exists a finite-dimensional algebra with radical cube zero, little
finitistic dimension two and infinite big finitistic dimension
\cite[Theorem~1.1]{ChenRadicalCube}.

Graham and Lehrer introduced cellular algebras and used the bilinear forms
on the cell modules to classify the simple modules of a cellular algebra over a field
\cite[Theorem~3.4]{GrahamLehrer}. Group algebras of symmetric groups and
their Hecke algebras are familiar examples \cite[\S1]{KoenigXiAffine}.
Xi proved that the partition algebra over a field is cellular for every
value of its parameter, and obtained the cellularity of Brauer and
Temperley--Lieb algebras from the same construction
\cite[Theorem~4.1 and Corollary~4.9]{XiPartition}.
Hartmann, Henke, Koenig and Paget proved that a
cellularly stratified algebra has finite little finitistic dimension if
and only if each of its stratum algebras does. Over an arbitrary field $k$,
this gives finiteness for the partition algebra $P_k(r,\delta)$ when
$\delta\ne0$ and for the Brauer algebra $B_k(r,\delta)$ when $r$ is odd
or $\delta\ne0$ \cite[Corollaries~7.5 and~7.6]{HHKP}.

For a finite-dimensional left standardly stratified algebra $B$ over a field,
with $s$ isomorphism classes of simple left $B$-modules,
\'Agoston, Happel, Luk\'acs and Unger proved that the left and right little
finitistic dimensions of $B$ are both at most $2s-2$
\cite[Theorems~2.1 and~3.1]{AHLU}.

Koenig and Xi described cellular algebras by chains of two-sided ideals.
Each layer is isomorphic, as a bimodule over the corresponding quotient algebra,
to the tensor product of a left cell module and the right cell module
obtained from it by the induced involution
\cite[\S3]{KoenigXiStructure}. In their definition of an affine cellular
algebra, each layer has its own commutative coefficient algebra. Their
examples include the affine Temperley--Lieb algebras and the extended
affine Hecke algebra of type $A$ with generic parameter
\cite[Proposition~2.5 and Theorem~5.7]{KoenigXiAffine}.
We consider affine cellular Artin $R$-algebras in the sense of
\cite[Definitions~3.1 and~4.1]{CKLSAffine}. In this setting each
coefficient algebra is artinian. Our main result bounds the big finitistic
dimension of $A$ in terms of the number of isomorphism classes of simple
left $A$-modules and the length of an affine cell chain.

\begin{theorem}\label{thm:cellular}
Let $A$ be an affine cellular Artin $R$-algebra with $s$ isomorphism
classes of simple left $A$-modules and an affine cell chain of length $m$.
Then
\[
 \Fd(A)=\Fd(A\opp)\le 2\min\{s,m\}-2.
\]
\end{theorem}

\begin{remark}\label{rem:cell-chains}
$(1)$ Both the number of isomorphism classes of simple left $A$-modules
and the length of every affine cell chain of $A$ are at least
$1+\lceil\Fd(A)/2\rceil$.

$(2)$ Let $0=J_0\subsetneq\cdots\subsetneq J_m=A$ be a cell chain of a cellular
algebra over a field. Let $s$ denote the number of isomorphism classes of its simple
left modules. Then $s$ is the number of indices $1\le j\le m$ for which
$(J_j/J_{j-1})^2\ne0$. In particular, $s\le m$,
with equality precisely when the given chain is a heredity chain
\cite[Lemma~2.1(1),(3)]{KoenigXiQuasi}.
\end{remark}

In Section~\ref{sec:criterion} we give an Ext criterion for bounding the big
finitistic dimension of an Artin algebra. In Section~\ref{sec:cells} we apply
the criterion to an affine cell chain and prove Theorem~\ref{thm:cellular}.
For a fixed affine cell chain, the level of a simple left $A$-module is the
index of the first ideal in the chain that acts nontrivially on it. If $r$
distinct levels occur, the proof gives $\Fd(A)\le 2r-2$.
In Section~\ref{sec:sharpness-examples} we construct examples in which the
minimum length $m$ of an affine cell chain is greater than, equal to or less
than $s$. These examples attain the bound in Theorem~\ref{thm:cellular},
with big finitistic dimension $2s-2$ for $s\le m$ and $2m-2$ for $m<s$.

We finish by fixing notation. For every integer $n\ge0$, put $[n]:=\{1,\ldots,n\}$,
with $[0]:=\varnothing$. Given a chain $J_\bullet\colon 0=J_0\subseteq\cdots\subseteq J_l=A$
of two-sided ideals, we define the level of a nonzero left $A$-module $M$
with respect to $J_\bullet$ by
\[
 \operatorname{lev}_{J_\bullet}(M):=\min\{j\in[l]\mid J_jM\ne0\}.
\]
The level of a simple left $A$-module $S$ is the unique $j\in[l]$
such that $J_{j-1}S=0$ and $J_jS=S$.

All algebras are assumed to be nonzero. Modules are left modules unless otherwise specified. For every bimodule $X$
between $R$-algebras, we require $rx=xr$ for all $r\in R$ and $x\in X$.
Write $\Dual:=\Hom_R(-,E_R(R/\rad(R)))$, where $E_R(R/\rad(R))$
is the injective envelope of $R/\rad(R)$ as an $R$-module.
We write $\add(X)$ for the full subcategory consisting of direct summands
of finite direct sums of copies of $X$. Set $\Omega_A^0(M):=M$ and
define $\Omega_A^{q+1}(M)$ as the
kernel of a projective cover of $\Omega_A^q(M)$ for $q\ge0$.
An $R$-involution is an $R$-linear anti-automorphism whose square is the
identity.

Given morphisms $f\colon U\to V$ and $g\colon V\to W$, we denote their
composite by $fg\colon U\to W$. We write $(u)f$ for the image of $u\in U$
under $f$, so that $(u)(fg)=((u)f)g$. For functors
$F\colon\mathcal C\to\mathcal D$ and $G\colon\mathcal D\to\mathcal E$,
we denote their composite by $GF\colon\mathcal C\to\mathcal E$. If $p$ is a path
from $i$ to $j$ and $q$ a path from $j$ to $k$, their product $pq$
is the path from $i$ to $k$ that first follows $p$ and then $q$.

\section{An Ext criterion for the big finitistic dimension}\label{sec:criterion}

Short exact sequences whose first nonzero terms are simple left modules yield an
Ext criterion for bounding the big finitistic dimension of an Artin algebra.

\textbf{From here through Remark~\ref{rem:little},} let $A$ be an Artin $R$-algebra.
Let $s\ge1$ be the number of isomorphism classes of simple left $A$-modules.
Choose one representative of each class and order the representatives as
$S_1,\ldots,S_s$. For $X\in\modu{A}$
and a simple left $A$-module $S$, let $[X:S]$ denote the composition
multiplicity of $S$ in $X$.

For each $i\in[s]$, fix a short exact sequence in $\modu{A}$
\begin{equation}\label{eq:socles}
 0\longrightarrow S_i\longrightarrow E_i\longrightarrow C_i\longrightarrow0
\end{equation}
such that $[C_i:S_j]=0$ whenever $i\le j\le s$.
Let $E:=\bigoplus_{i=1}^s E_i$. The \emph{height} $h$ of the family of short
exact sequences \eqref{eq:socles} is the largest integer $r\ge0$
for which there exist $i_0,\ldots,i_r\in[s]$ such that
\begin{equation}\label{eq:heights}
 [C_{i_{l-1}}:S_{i_l}]\ge1 \qquad\text{for every }l\in[r].
\end{equation}
For each $i\in[s]$, let $h_i$ be the largest
$r$ for which \eqref{eq:heights} holds with $i_0=i$.

By the condition on the composition factors of $C_i$, we have $i_l<i_{l-1}$
for every $l\in[r]$. Thus $r\le s-1$ and the maxima exist.
By definition, $h=\max\{h_i\mid i\in[s]\}$.


To bound $h$, it suffices in some applications to label the simple
modules so that every composition factor of $C_i$ has a strictly larger label
than that of $S_i$. The following lemma records this estimate and a bound in terms
of the number of nonzero cokernels.

\begin{lemma}\label{lem:height-properties}
$(1)$ If $i,j\in[s]$ and $[C_i:S_j]\ge1$, then
$h_j+1\le h_i$. Moreover,
$h\le|\{i\in[s]\mid C_i\ne0\}|=|\{i\in[s]\mid E_i\not\cong S_i\text{ in }\modu{A}\}|\le s-1$.

$(2)$ Let $P$ be a partially ordered set and let $w\colon\{S_1,\ldots,S_s\}\to P$
be a map.
For all $i,j\in[s]$ with $[C_i:S_j]\ge1$, assume that
$w(S_i)\le w(S_j)$ and $w(S_i)\ne w(S_j)$.
Then $h\le|\Image(w)|-1$.
\end{lemma}
\begin{proof}
\textup{(1)} Suppose $[C_i:S_j]\ge1$. Choose $j_0,\ldots,j_{h_j}$ satisfying
\eqref{eq:heights} with $j_0=j$. Then $i,j_0,\ldots,j_{h_j}$ also satisfy
\eqref{eq:heights}, so $h_i\ge h_j+1$.

Choose a sequence $i_0,\ldots,i_h$ satisfying \eqref{eq:heights}.
Since $i_0>\cdots>i_h$ and $C_{i_l}\ne0$ for $0\le l<h$, we have
$h\le|\{i\in[s]\mid C_i\ne0\}|$. By \eqref{eq:socles}, $C_i=0$ exactly when
$E_i\cong S_i$ as left $A$-modules, and $C_1=0$. This proves the remaining bounds.

\smallskip
\textup{(2)} Choose $i_0,\ldots,i_h\in[s]$ as in \eqref{eq:heights}.
For each $l\in[h]$, the hypothesis on $w$ gives $w(S_{i_{l-1}})<w(S_{i_l})$.
Thus $\Image(w)$ contains at least $h+1$ elements, so $h\le|\Image(w)|-1$.
\end{proof}

For every $M\in\Modu{A}$ and every integer $d\ge0$, the criterion for
semiprimary rings in \cite[Proposition~7(e),(f)]{AuslanderGlobal} gives
\begin{equation}\label{eq:last}
 \pd_A(M)\le d\quad\Longleftrightarrow\quad
 \Ext_A^{d+1}\Bigl(M,\bigoplus_{i=1}^s S_i\Bigr)=0.
\end{equation}

By \eqref{eq:last}, to show that $\pd_A(M)\le d$, it suffices to prove that
$\Ext_A^{d+1}(M,S_i)=0$ for every $i\in[s]$. Suppose $p\ge0$ is an integer
and $\Ext_A^q(M,E)=0$ for all $q>p$. The next lemma shows that we can take $d=p+h$.

\begin{lemma}\label{lem:height}
Let $M$ be a left $A$-module and let $p\ge0$ be an integer.
If $\Ext_A^q(M,E)=0$ for every integer $q\ge p+1$, then $\pd_A(M)\le p+h$.
\end{lemma}
\begin{proof}
We prove $\Ext_A^q(M,S_i)=0$ for $i\in[s]$ and $q\ge p+h_i+1$ by induction on $i$.
Fix $i\in[s]$ and assume the assertion for all $j<i$. Let $q\ge p+h_i+1$ be an integer.
Take a composition series $0=L_0\subsetneq\cdots\subsetneq L_d=C_i$
in $\modu{A}$, with $d=0$ if $C_i=0$. For each $l\in[d]$, the quotient
$L_l/L_{l-1}$ is isomorphic as a left $A$-module to some $S_j$ with $j\le i-1$.
Lemma~\ref{lem:height-properties}$(1)$ gives $h_j+1\le h_i$, so $q-1\ge p+h_j+1$.
By the induction hypothesis, $\Ext_A^{q-1}(M,L_l/L_{l-1})=0$.
The long exact Ext sequence for $0\to L_{l-1}\to L_l\to L_l/L_{l-1}\to0$
now gives $\Ext_A^{q-1}(M,L_l)=0$ by induction on $l$, starting with $L_0=0$.
In particular, $\Ext_A^{q-1}(M,C_i)=0$.
Now \eqref{eq:socles} gives an exact sequence of $R$-modules
\[
 0=\Ext_A^{q-1}(M,C_i)\longrightarrow\Ext_A^q(M,S_i)
 \longrightarrow\Ext_A^q(M,E_i)=0.
\]
Thus $\Ext_A^q(M,S_i)=0$. Taking $q=p+h+1$ for every
$i\in[s]$ and applying \eqref{eq:last} gives $\pd_A(M)\le p+h$.
\end{proof}

The next proposition shows that to bound $\Fd(A)$, it suffices to check
$\Ext_A^n(N,E)=0$ for every countably generated left $A$-module $N$ of
finite projective dimension.

\begin{proposition}\label{prop:criterion}
Let $n\ge1$ be an integer. Suppose $\Ext_A^n(N,E)=0$ for every countably generated left $A$-module
$N$ of finite projective dimension. Then the following statements hold.

$(1)$ Every $M\in\Modu{A}$ of finite
projective dimension satisfies $\Ext_A^q(M,E)=0$ for all $q\ge n$.

$(2)$ $\Fd(A)\le n-1+h\le n+s-2$.
\end{proposition}

\begin{proof}
\textup{(1)} Let $M\in\Modu{A}$ have finite projective dimension.
Since $A$ is left noetherian, it follows from \cite[Proposition~2.1]{HZSmalo}
that $M$ is the directed union of its countably generated submodules $N$
satisfying $\pd_A(N)\le\pd_A(M)$. Since $E$ is finitely generated over the Artin algebra $A$,
it is pure-injective by \cite[Corollary~1.2.22(b), p.~38]{GoebelTrlifaj}.
By \cite[Lemma~3.3.4]{GoebelTrlifaj},
there is an $R$-module isomorphism
\[
 \Ext_A^n(M,E)\cong\varprojlim_N\Ext_A^n(N,E)=0.
\]
For $q>n$, the module $\Omega_A^{q-n}(M)$ also has finite projective dimension.
Applying the degree-$n$ result to this module and shifting dimensions gives
the following $R$-module isomorphism.
\[
 \Ext_A^q(M,E)\cong\Ext_A^n(\Omega_A^{q-n}(M),E)=0.
\]

\smallskip
\textup{(2)} By $(1)$, every left $A$-module $M$ of finite projective dimension
satisfies the hypothesis of Lemma~\ref{lem:height} with $p=n-1$.
Thus $\Fd(A)\le n-1+h$, and
Lemma~\ref{lem:height-properties}$(1)$ gives $h\le s-1$.
\end{proof}

\begin{remark}\label{rem:little}
Let $n\ge1$ be an integer. If $\Ext_A^n(M,E)=0$ for every $M\in\modu{A}$
of finite projective dimension, then $\fd(A)\le n-1+h\le n+s-2$.
\end{remark}

We next introduce the twisted dual used in the proof of the cell-filtration bound.
Let $\Lambda$ be an Artin $R$-algebra. For each $R$-algebra anti-automorphism
$\omega$ of $\Lambda$, restriction of scalars along the $R$-algebra
isomorphism $\omega\colon\Lambda\opp\to\Lambda$ gives the exact equivalence
\[
  \Phi_\omega\colon \Modu{\Lambda}\xrightarrow{\sim}\Modu{\Lambda\opp}.
\]
For a left $\Lambda$-module $M$, we have $\Phi_\omega(M)=M$ as $R$-modules.
The right $\Lambda$-action on $\Phi_\omega(M)$ is given by
$x\cdot a:=((a)\omega)x$ for $x\in M$ and $a\in\Lambda$. On homomorphisms of left $\Lambda$-modules,
$\Phi_\omega$ sends each map to the same $R$-linear map between the corresponding
right $\Lambda$-modules.
We define the \emph{twisted dual} by
$\Psi_\omega:=\Dual\Phi_\omega\colon(\Modu{\Lambda})\opp\longrightarrow\Modu{\Lambda}$.

\Needspace{6\baselineskip}
We record the adjunction and dimension-shifting formulas for the twisted dual.

\begin{lemma}\label{lem:twisted-duality}
Let $U,M\in\Modu{\Lambda}$.

$(1)$ The functor $\Psi_\omega$ is exact. It sends projective left $\Lambda$-modules to
injective left $\Lambda$-modules and injective left $\Lambda$-modules to projective left
$\Lambda$-modules (cf.~\cite[Lemma~1.2]{KrauseSolberg}). The functor $\Psi_{\omega^{-1}}\colon
\Modu{\Lambda}\to(\Modu{\Lambda})\opp$ is left adjoint to
$\Psi_\omega\colon(\Modu{\Lambda})\opp\to\Modu{\Lambda}$.
The adjunction is given by the following natural $R$-module isomorphism
\[
 \Hom_\Lambda(U,\Psi_\omega(M))
 \cong \Hom_\Lambda(M,\Psi_{\omega^{-1}}(U)).
\]
Their restrictions give mutually quasi-inverse equivalences between
$(\modu{\Lambda})\opp$ and $\modu{\Lambda}$.
For each integer $q\ge0$ there is a natural $R$-module isomorphism
\[
 \Ext_\Lambda^q(U,\Psi_\omega(M))
 \cong \Ext_\Lambda^q(M,\Psi_{\omega^{-1}}(U)).
\]
If $F$ is an $R$-algebra and $U$ is a $\Lambda$-$F$-bimodule,
this is an isomorphism of left $F$-modules.

$(2)$ Let $F$ and $U$ be as in the last assertion of $(1)$.
Let $V$ be a left $F$-module and let $q\ge0$ be an integer.
If $q=0$ or $V$ is projective, there is a natural $R$-module isomorphism
\begin{equation}\label{eq:twisted-layer-adjunction}
 \Ext_\Lambda^q(U\otimes_F V,\Psi_\omega(M))
 \cong \Hom_F\bigl(V,\Ext_\Lambda^q(M,\Psi_{\omega^{-1}}(U))\bigr).
\end{equation}

$(3)$ For every integer $q\ge1$ there is an $R$-module isomorphism
\[
 \Ext_\Lambda^{q+2}(M,\Psi_\omega(M))
 \cong \Ext_\Lambda^q(\Omega_\Lambda(M),\Psi_\omega(\Omega_\Lambda(M))).
\]
\end{lemma}

\section{Cell filtrations and bounds on finitistic dimension}\label{sec:cells}

We use the sandwich filtrations of Guay and Wilcox \cite{GuayWilcox} to determine,
for a nonzero left $A$-module $M$ of finite projective dimension, the largest $q$
for which $\Ext_A^q(M,\Psi_\omega(M))\ne0$. We use this result to prove
Theorem~\ref{thm:cellular}.

\textbf{For Lemmas~\ref{lem:tensor-filtration} and~\ref{lem:square},} let $A$ be an
Artin $R$-algebra and fix a filtration $J_\bullet$ of $A$ by two-sided ideals
\[
  0=J_0\subseteq J_1\subseteq\cdots\subseteq J_l=A,
\]
where $l\ge1$. For each $j\in[l]$, choose a division $R$-algebra $F_j$, an $A$-$F_j$-bimodule $U_j$,
an $F_j$-$A$-bimodule $W_j$, and an $A$-$A$-bimodule isomorphism
\[
  J_j/J_{j-1}\cong U_j\otimes_{F_j}W_j.
\]

For each left $A$-module $Z$, each $j\in[l]$ and each integer $q\ge0$,
we apply the tensor--Hom adjunction to a projective resolution of $Z$ and use the
exactness of $\Dual$ to obtain a natural isomorphism of right $F_j$-modules
\begin{equation}\label{eq:ext-tor-dual}
 \Ext_A^q(Z,\Dual(W_j))\cong \Dual\bigl(\Tor_q^A(W_j,Z)\bigr).
\end{equation}

\begin{lemma}\label{lem:tensor-filtration}
Let $X$ be a left $A$-module and let $r$ be an integer with $0\le r\le l$.
Suppose that $\Ext_A^1(X,\Dual(W_j))=0$ for every $j\in[r]$.

$(1)$ For $0\le j\le r$, we have $\Tor_1^A(J_j,X)=0$.
For each $j\in[r]$, the following sequence of left $A$-modules is exact.
\begin{equation}\label{eq:tensored-ideal-layer}
 0\longrightarrow J_{j-1}\otimes_A X\longrightarrow J_j\otimes_A X
 \longrightarrow (J_j/J_{j-1})\otimes_A X\longrightarrow0.
\end{equation}
The monomorphisms in \eqref{eq:tensored-ideal-layer} give a filtration of
$J_r\otimes_A X$ by left $A$-submodules
\[
 0=J_0\otimes_A X\subseteq\cdots\subseteq J_r\otimes_A X.
\]

$(2)$ Let $Y$ be a left $A$-module. Let $a,b,q$ be integers with $0\le a\le b\le r$ and $q\ge1$.
Suppose that $\Ext_A^q((J_j/J_{j-1})\otimes_A X,Y)=0$ for $a+1\le j\le b$. Then
\[
 \Ext_A^q\bigl((J_b\otimes_A X)/(J_a\otimes_A X),Y\bigr)=0,
\]
and restriction induces an epimorphism of $R$-modules
\[
 \Ext_A^{q-1}(J_b\otimes_A X,Y)\twoheadrightarrow\Ext_A^{q-1}(J_a\otimes_A X,Y).
\]
\end{lemma}
\begin{proof}
\textup{(1)} For each $j\in[r]$, \eqref{eq:ext-tor-dual} and faithfulness of $\Dual$
give $\Tor_1^A(W_j,X)=0$. As a right $A$-module, $J_j/J_{j-1}$ is isomorphic
to a direct sum of copies of $W_j$ since $U_j$ is a free right $F_j$-module.
Hence $\Tor_1^A(J_j/J_{j-1},X)=0$. The long exact Tor sequence of
$0\to J_{j-1}\to J_j\to J_j/J_{j-1}\to0$ gives \eqref{eq:tensored-ideal-layer}
and an epimorphism $\Tor_1^A(J_{j-1},X)\twoheadrightarrow\Tor_1^A(J_j,X)$ of left $A$-modules.
Since $J_0=0$, induction on $j$ gives $\Tor_1^A(J_j,X)=0$ for $0\le j\le r$.

\smallskip
\textup{(2)} For $a\le j\le b$, let $Q_j:=(J_j\otimes_A X)/(J_a\otimes_A X)$.
For $a+1\le j\le b$, \eqref{eq:tensored-ideal-layer} induces a short exact sequence of left $A$-modules
\[
 0\longrightarrow Q_{j-1}\longrightarrow Q_j
 \longrightarrow (J_j/J_{j-1})\otimes_A X\longrightarrow0.
\]
Since $\Ext_A^q((J_j/J_{j-1})\otimes_A X,Y)=0$, the long exact Ext sequence gives
an $R$-module monomorphism $\Ext_A^q(Q_j,Y)\hookrightarrow\Ext_A^q(Q_{j-1},Y)$.
Starting with $Q_a=0$, we obtain $\Ext_A^q(Q_b,Y)=0$ by induction on $j$.
In the long exact Ext sequence of $0\to J_a\otimes_A X\to J_b\otimes_A X\to Q_b\to0$,
the term following restriction in degree $q-1$ is $\Ext_A^q(Q_b,Y)=0$.
Hence restriction is an epimorphism.
\end{proof}

\textbf{For Lemma~\ref{lem:square},} fix an $R$-algebra anti-automorphism $\omega$ of $A$
and a nonzero left $A$-module $M$ of finite projective dimension.
Set $T:=\bigoplus_{j=1}^{l}\Dual(W_j)$ and $\lambda:=\operatorname{lev}_{J_\bullet}(M)$.

Since $J_{\lambda-1}M=0$, multiplication induces an epimorphism of left
$A$-modules $(J_\lambda/J_{\lambda-1})\otimes_A M\twoheadrightarrow J_\lambda M$.
By the choice of $\lambda$, we have $J_\lambda M\ne0$, so $W_\lambda\otimes_A M\ne0$.
By tensor--Hom adjunction, we have an isomorphism of right $F_\lambda$-modules
\[
 \Hom_A(M,\Dual(W_\lambda))\cong \Dual(W_\lambda\otimes_A M)\ne0.
\]
Since $\Dual(W_\lambda)$ is a direct summand of $T$, we have $\Hom_A(M,T)\ne0$. Set
\[
 t(M):=\max\{q\in\mathbb Z_{\ge0}\mid\Ext_A^q(M,T)\ne0\}.
\]
This maximum exists because the set contains $0$ and $\Ext_A^q(M,T)=0$ for $q>\pd_A(M)$.

\begin{lemma}\label{lem:square}
Assume that $\add(W_j)=\add(\Phi_{\omega^{-1}}(U_j))$ in $\Modu{A\opp}$ for each $j\in[l]$.

$(1)$ $\max\{q\ge0\mid\Ext_A^q(M,\Psi_\omega(M))\ne0\}=2t(M)$.
In particular, $2t(M)\le\pd_A(M)$.

$(2)$ Suppose that for some ordering $S_1,\ldots,S_s$ of representatives of the
isomorphism classes of simple left $A$-modules there are short exact sequences
as in \eqref{eq:socles}, with $[C_i:S_j]=0$ for $i\le j\le s$
and $E_i\in\add(T)$ in $\Modu{A}$ for every $i\in[s]$.
Let $h$ be the height of this family of short exact sequences, as defined by \eqref{eq:heights}.
Then $\pd_A(M)\le t(M)+h$.

In particular, $t(M)\le h$ and $\Fd(A)\le 2h$.
\end{lemma}
\begin{proof}
\textup{(1)} Let $X\in\Modu{A}$. For each $j\in[l]$ and each integer $q\ge0$,
apply \eqref{eq:twisted-layer-adjunction} from Lemma~\ref{lem:twisted-duality}$(2)$
with $\Lambda=A$, $U=U_j$ and $V=W_j\otimes_A X$.
The Hom group between two nonzero left modules over the division $R$-algebra $F_j$ is nonzero.
Thus the $A$-$A$-bimodule isomorphism for the $j$th layer and the equality
$\add(\Psi_{\omega^{-1}}(U_j))=\add(\Dual(W_j))$ in $\Modu{A}$ give
\begin{equation}\label{eq:layer-detection}
\begin{aligned}
 &\Ext_A^q\bigl((J_j/J_{j-1})\otimes_A X,\Psi_\omega(M)\bigr)\ne0\\
 &\qquad\Longleftrightarrow\quad
 W_j\otimes_A X\ne0 \quad\text{and}\quad \Ext_A^q(M,\Dual(W_j))\ne0.
\end{aligned}
\end{equation}

Take $X:=\Omega_A^{t(M)}(M)$. For each $j\in[l]$, dimension shifting gives
the following isomorphism of right $F_j$-modules.
\[
 \Ext_A^1(X,\Dual(W_j))\cong\Ext_A^{t(M)+1}(M,\Dual(W_j))=0.
\]
Thus Lemma~\ref{lem:tensor-filtration}$(1)$ applies with $r=l$. Under the multiplication
isomorphism $A\otimes_A X\cong X$ of left $A$-modules, the filtration in
Lemma~\ref{lem:tensor-filtration}$(1)$ takes the form
\[
 0=J_0X\subseteq J_1X\subseteq\cdots\subseteq J_lX=X.
\]
For each integer $q\ge t(M)+1$ and each $j\in[l]$, the definition of $t(M)$ gives
$\Ext_A^q(M,\Dual(W_j))=0$. Hence \eqref{eq:layer-detection} gives
\[
 \Ext_A^q\bigl((J_j/J_{j-1})\otimes_A X,\Psi_\omega(M)\bigr)=0.
\]
Taking $Y=\Psi_\omega(M)$, $a=0$ and $b=l$ in Lemma~\ref{lem:tensor-filtration}$(2)$
gives $\Ext_A^q(X,\Psi_\omega(M))=0$.
Dimension shifting gives $\Ext_A^p(M,\Psi_\omega(M))=0$ for $p\ge2t(M)+1$.
For each $j\in[l]$, Lemma~\ref{lem:tensor-filtration}$(2)$ with $a=j$, $b=l$
and $q=t(M)+1$ shows that the restriction map in the following display is an epimorphism of $R$-modules.
\begin{equation}\label{eq:syzygy-restriction}
 \Ext_A^{t(M)}(X,\Psi_\omega(M))
 \twoheadrightarrow \Ext_A^{t(M)}(J_j\otimes_A X,\Psi_\omega(M)).
\end{equation}

If $t(M)=0$, then $X=M$. As shown above,
$W_\lambda\otimes_A M\ne0$ and $\Hom_A(M,\Dual(W_\lambda))\ne0$.
By \eqref{eq:layer-detection}, there is a nonzero homomorphism of left $A$-modules
$(J_\lambda/J_{\lambda-1})\otimes_A M\to\Psi_\omega(M)$. Precomposing this homomorphism with the canonical epimorphism
$J_\lambda\otimes_A M\twoheadrightarrow (J_\lambda/J_{\lambda-1})\otimes_A M$
gives a nonzero homomorphism. Hence
$\Hom_A(M,\Psi_\omega(M))\ne0$ by \eqref{eq:syzygy-restriction} with $j=\lambda$.

Suppose $t(M)\ge1$. Since $\Ext_A^{t(M)}(M,T)\ne0$, the following minimum exists.
\[
 \varsigma(M):=\min\{u\in[l]\mid\Ext_A^{t(M)}(M,\Dual(W_u))\ne0\}.
\]
Take the projective cover sequence
$0\to X\to P\to N\to0$ for $N:=\Omega_A^{t(M)-1}(M)$.
For each $u\in[\varsigma(M)-1]$, dimension shifting and the choice of $\varsigma(M)$ give
the following isomorphism of right $F_u$-modules.
\[
 \Ext_A^1(N,\Dual(W_u))\cong\Ext_A^{t(M)}(M,\Dual(W_u))=0.
\]
Lemma~\ref{lem:tensor-filtration}$(1)$ with $r=\varsigma(M)-1$ gives $\Tor_1^A(J_{\varsigma(M)-1},N)=0$.
For each $u\in[\varsigma(M)-1]$, the equality $\Ext_A^{t(M)}(M,\Dual(W_u))=0$ and
\eqref{eq:layer-detection} also give
\[
 \Ext_A^{t(M)}\bigl((J_u/J_{u-1})\otimes_A N,\Psi_\omega(M)\bigr)=0.
\]
Lemma~\ref{lem:tensor-filtration}$(2)$ with $X=N$, $Y=\Psi_\omega(M)$, $a=0$,
$b=\varsigma(M)-1$ and $q=t(M)$ therefore gives
\[
 \Ext_A^{t(M)}(J_{\varsigma(M)-1}\otimes_A N,\Psi_\omega(M))=0.
\]
Since $\Tor_1^A(J_{\varsigma(M)-1},N)=0$, applying $J_{\varsigma(M)-1}\otimes_A-$ to $0\to X\to P\to N\to0$
gives a short exact sequence of left $A$-modules
\begin{equation}\label{eq:partial-syzygy-sequence}
 0\longrightarrow J_{\varsigma(M)-1}\otimes_A X\longrightarrow J_{\varsigma(M)-1}\otimes_A P
  \longrightarrow J_{\varsigma(M)-1}\otimes_A N\longrightarrow0.
\end{equation}
The projectivity of the left $A$-module $P$ gives $\Ext_A^1(P,\Dual(W_j))=0$ for each $j\in[l]$.
We have already shown that $\Ext_A^1(X,\Dual(W_j))=0$ for each $j\in[l]$.
Thus Lemma~\ref{lem:tensor-filtration}$(1)$ gives \eqref{eq:tensored-ideal-layer}
at $j=\varsigma(M)$ for both $P$ and $X$.
The monomorphism $X\to P$ of left $A$-modules induces the vertical maps in the following commutative
square of $R$-modules. The horizontal maps are the connecting homomorphisms.
\[
 \begin{array}{ccc}
 \Ext_A^{t(M)-1}(J_{\varsigma(M)-1}\otimes_A P,\Psi_\omega(M))
 &\xrightarrow{\ \delta_P\ }&
 \Ext_A^{t(M)}((J_{\varsigma(M)}/J_{\varsigma(M)-1})\otimes_A P,\Psi_\omega(M))\\
 \big\downarrow && \big\downarrow{\scriptstyle\rho}\\
 \Ext_A^{t(M)-1}(J_{\varsigma(M)-1}\otimes_A X,\Psi_\omega(M))
 &\xrightarrow{\ \delta_X\ }&
 \Ext_A^{t(M)}((J_{\varsigma(M)}/J_{\varsigma(M)-1})\otimes_A X,\Psi_\omega(M)).
 \end{array}
\]
In the long exact Ext sequence of \eqref{eq:partial-syzygy-sequence}, the term
following the left vertical homomorphism is $\Ext_A^{t(M)}(J_{\varsigma(M)-1}\otimes_A N,\Psi_\omega(M))=0$.
Thus the left vertical homomorphism is an epimorphism. Commutativity gives
$\Image(\delta_X)=\Image(\delta_P\rho)\subseteq\Image(\rho)$.
This inclusion induces
an $R$-module epimorphism $\Coker(\delta_X)\twoheadrightarrow\Coker(\rho)$.

Let $\alpha\colon W_{\varsigma(M)}\otimes_A X\to W_{\varsigma(M)}\otimes_A P$ be the homomorphism of left
$F_{\varsigma(M)}$-modules induced by $X\to P$.
Since $P$ is projective as a left $A$-module, the long exact Tor sequence of $0\to X\to P\to N\to0$
and dimension shifting give isomorphisms of left $F_{\varsigma(M)}$-modules
\[
 \Ker(\alpha)\cong\Tor_1^A(W_{\varsigma(M)},N)\cong\Tor_{t(M)}^A(W_{\varsigma(M)},M).
\]
By naturality of \eqref{eq:twisted-layer-adjunction}, $\rho$ corresponds to
$\Hom_{F_{\varsigma(M)}}(\alpha,\Ext_A^{t(M)}(M,\Psi_{\omega^{-1}}(U_{\varsigma(M)})))$.
Since $F_{\varsigma(M)}$ is a division $R$-algebra, the short exact sequence of left $F_{\varsigma(M)}$-modules
\[
 0\longrightarrow\Ker(\alpha)\longrightarrow W_{\varsigma(M)}\otimes_A X
 \longrightarrow\Image(\alpha)\longrightarrow0
\]
splits. Moreover, $\Image(\alpha)$ is a direct summand of $W_{\varsigma(M)}\otimes_A P$ as a left
$F_{\varsigma(M)}$-module. Thus every homomorphism of left $F_{\varsigma(M)}$-modules from $\Image(\alpha)$
to $\Ext_A^{t(M)}(M,\Psi_{\omega^{-1}}(U_{\varsigma(M)}))$ extends to $W_{\varsigma(M)}\otimes_A P$.
Applying $\Hom_{F_{\varsigma(M)}}(-,\Ext_A^{t(M)}(M,\Psi_{\omega^{-1}}(U_{\varsigma(M)})))$ to the
displayed sequence therefore gives an $R$-module isomorphism
\[
 \Coker(\rho)\cong
 \Hom_{F_{\varsigma(M)}}\bigl(\Tor_{t(M)}^A(W_{\varsigma(M)},M),
                  \Ext_A^{t(M)}(M,\Psi_{\omega^{-1}}(U_{\varsigma(M)}))\bigr).
\]
By the choice of $\varsigma(M)$, $\Ext_A^{t(M)}(M,\Dual(W_{\varsigma(M)}))\ne0$.
Hence $\Tor_{t(M)}^A(W_{\varsigma(M)},M)\ne0$ by \eqref{eq:ext-tor-dual}, and
$\Ext_A^{t(M)}(M,\Psi_{\omega^{-1}}(U_{\varsigma(M)}))\ne0$ since
$\Dual(W_{\varsigma(M)})\in\add(\Psi_{\omega^{-1}}(U_{\varsigma(M)}))$.
Both arguments of the Hom group in the preceding display are nonzero left modules
over the division $R$-algebra $F_{\varsigma(M)}$. Hence there is a nonzero homomorphism
from the first to the second. Thus $\Coker(\rho)\ne0$, and the epimorphism above gives $\Coker(\delta_X)\ne0$.

In the long exact Ext sequence of \eqref{eq:tensored-ideal-layer} for $X$ and $j=\varsigma(M)$,
the kernel of the homomorphism following $\delta_X$ is $\Image(\delta_X)$.
This gives an $R$-module monomorphism
\[
 \Coker(\delta_X)\hookrightarrow \Ext_A^{t(M)}(J_{\varsigma(M)}\otimes_A X,\Psi_\omega(M)).
\]
Since $\Coker(\delta_X)\ne0$, we have $\Ext_A^{t(M)}(J_{\varsigma(M)}\otimes_A X,\Psi_\omega(M))\ne0$.
Thus \eqref{eq:syzygy-restriction} with $j=\varsigma(M)$ gives $\Ext_A^{t(M)}(X,\Psi_\omega(M))\ne0$.
Since $t(M)\ge1$ and $X=\Omega_A^{t(M)}(M)$, dimension shifting gives
an $R$-module isomorphism
\[
 \Ext_A^{2t(M)}(M,\Psi_\omega(M))
 \cong \Ext_A^{t(M)}(X,\Psi_\omega(M))\ne0.
\]
Since $\Ext_A^p(M,\Psi_\omega(M))=0$ for $p\ge2t(M)+1$, this proves $(1)$.

\smallskip
\textup{(2)} For every $i\in[s]$ and every integer $q\ge t(M)+1$,
$E_i\in\add(T)$ gives $\Ext_A^q(M,E_i)=0$.
Lemma~\ref{lem:height} now gives $\pd_A(M)\le t(M)+h$. Combining this bound with
$2t(M)\le\pd_A(M)$ from $(1)$ gives $t(M)\le h$. Hence $\pd_A(M)\le2h$ for
every nonzero left $A$-module of finite projective dimension. Taking the supremum gives $\Fd(A)\le2h$.
\end{proof}

For $R$-modules $M,N$, let $\tau_{M,N}\colon M\otimes_R N\to N\otimes_R M$
be the $R$-module isomorphism given by $(m\otimes n)\tau_{M,N}:=n\otimes m$.
Carvalho, Koenig, Lomp and Shalile \cite[Definitions~3.1 and~4.1]{CKLSAffine}
give a version of the Koenig--Xi definition \cite[Definition~2.1]{KoenigXiAffine}
over a commutative noetherian ring. We use this version over the commutative
artinian ring~$R$.

\begin{definition}\label{def:affine-cellular}
Let $A$ be an Artin $R$-algebra with an $R$-involution $i$.
A two-sided ideal $J$ of $A$ is called
an \emph{affine cell ideal} if the following conditions are satisfied.

$(1)$ $(J)i=J$.

$(2)$ There exist a free $R$-module $V$ of finite rank and a finitely
generated commutative unital $R$-algebra $B$ with an $R$-involution $\sigma$
such that $\Delta:=V\otimes_R B$ is an $A$-$B$-bimodule with its natural
right $B$-module structure.

$(3)$ Give $\Delta':=B\otimes_R V$ its natural left $B$-module structure.
For $a\in A$, $b\in B$ and $v\in V$, define the right $A$-action by
\[
  (b\otimes v)a:=\bigl((a)i\cdot(v\otimes b)\bigr)\tau_{V,B}.
\]
There is an $A$-$A$-bimodule isomorphism
$\alpha\colon J\to\Delta\otimes_B\Delta'$ such that the following
diagram commutes.
\[
\begin{array}{ccc}
  J & \xrightarrow{\ \alpha\ } & \Delta\otimes_B\Delta' \\[3pt]
  {\scriptstyle i}\,\Big\downarrow
    & & \Big\downarrow\,{\scriptstyle\theta} \\[3pt]
  J & \xrightarrow{\ \alpha\ } & \Delta\otimes_B\Delta'
\end{array}
\]
For $u,v\in V$ and $b,c\in B$, the $R$-linear map $\theta$ is given by
\[
  \bigl((u\otimes b)\otimes_B(c\otimes v)\bigr)\theta
  :=\bigl(v\otimes(c)\sigma\bigr)
     \otimes_B\bigl((b)\sigma\otimes u\bigr).
\]

In this description of $J$, we call $B$ the \emph{coefficient algebra}.
The $A$-$B$-bimodule $\Delta$ is called a \emph{cell lattice} of $J$.
An affine cell ideal with coefficient algebra $R$ is called a \emph{cell ideal}.

The algebra $A$ is called \emph{affine cellular} if it admits an $R$-module
decomposition $A=J'_1\oplus\cdots\oplus J'_m$, for some integer $m\ge1$,
with the following properties. Each $J'_j$ is stable under $i$.
Set $J_j:=\bigoplus_{l=1}^{j}J'_l$ for $j\in[m]$. These partial sums form a chain of two-sided ideals
\[
  0=J_0\subsetneq J_1\subsetneq\cdots\subsetneq J_m=A,
\]
and $J_j/J_{j-1}$ is an affine cell ideal of $A/J_{j-1}$ with
respect to the induced $R$-involution for every $j\in[m]$.
Such a chain is called an \emph{affine cell chain} of length $m$.
For $j\in[m]$, the ideal $J_j/J_{j-1}$ of $A/J_{j-1}$ is the $j$th \emph{cell layer}.
Write $V_j,B_j,\sigma_j,\Delta(j),\Delta'(j)$ for the objects in $(2)$ and $(3)$
for this cell layer. Its coefficient algebra is $B_j$, with $R$-involution $\sigma_j$.

An affine cell chain with $B_j=R$ for every $j\in[m]$ is called a
\emph{cell chain}. The algebra $A$ with its $R$-involution $i$ is called
\emph{cellular} if it admits a cell chain. The $j$th \emph{cell module} of
a cell chain is $\Delta(j):=V_j\otimes_R R$, regarded as a left $A$-module
via the quotient map $A\twoheadrightarrow A/J_{j-1}$.
\end{definition}

\begin{remark}\label{rem:affine-cell-layers}
$(1)$ In an affine cell chain of an Artin $R$-algebra, each $B_j$ is a
commutative Artin $R$-algebra. For each maximal ideal
$\mathfrak m$ of $B_j$, put $F_{\mathfrak m}:=B_j/\mathfrak m$.

$(2)$ Every commutative Artin $R$-algebra $A$ is affine cellular for the
identity $R$-involution and the affine cell chain $0\subsetneq A$,
with $V_1:=R$ and $B_1:=A$.

$(3)$ The cell chains of Definition~\ref{def:affine-cellular} are exactly
the cell chains over $R$ in the sense of \cite[Definition~3.2]{KoenigXiStructure}. For a
layer $J=J_j/J_{j-1}$, let $\bar i$ be the induced $R$-involution on
$A/J_{j-1}$. By $R$-linearity, $\identity_R$ is the only $R$-involution
on $R$. The defining $(A/J_{j-1})$-$(A/J_{j-1})$-bimodule isomorphism for $B_j=R$ is
$\alpha\colon J\xrightarrow{\sim}\Delta(j)\otimes_R\Delta'(j)$,
which carries $\bar i$ to the map $\theta$ of
Definition~\ref{def:affine-cellular}$(3)$ with $B_j=R$. For an $R$-basis vector $w$ of
$\Delta'(j)$, the inverse image of $\Delta(j)\otimes_R Rw$ under
$\alpha$ is a left ideal $L$ of $A/J_{j-1}$ contained in $J$.
As a left $A/J_{j-1}$-module, $L$ is isomorphic to $\Delta(j)$. By
Definition~\ref{def:affine-cellular}$(3)$, $\Delta'(j)$ is isomorphic to $(L)\bar i$
as a right $A/J_{j-1}$-module. Thus $J\cong L\otimes_R\bigl((L)\bar i\bigr)$
as $(A/J_{j-1})$-$(A/J_{j-1})$-bimodules, with the switch condition
required by the cited definition. Conversely, for a cell ideal in that
definition, take $V_j=L$ and $B_j=R$.

By \cite[\S3]{KoenigXiStructure}, an algebra admits such a cell chain if and
only if it admits a cellular basis as defined in
\cite[Definition~1.1]{GrahamLehrer}. Examples of cellular algebras include partition, Brauer and Temperley--Lieb
algebras \cite[Theorem~4.1 and Corollary~4.9]{XiPartition}, Hecke algebras of finite type \cite[Theorem~1.1]{GeckFiniteHecke}, and centrosymmetric matrix algebras \cite[Theorem~3.3]{XiYin}.
\end{remark}

In his proof of cellularity for partition algebras, Xi refines each layer
using a cell chain of the cellular algebra occurring in that layer
\cite[Lemma~3.3]{XiPartition}. For an affine cell ideal, Koenig and Xi
describe the subbimodules corresponding to ideals of $B_j$
\cite[Proposition~2.2(3)]{KoenigXiAffine}.

An affine cell chain is a sandwich filtration over the $B_j$ \cite[p.~4107]{GuayWilcox}.
For each $j\in[m]$, a composition series of the regular left $B_j$-module is
a sandwich filtration over the residue fields of $B_j$, since each factor with annihilator
$\mathfrak m$ is isomorphic to $F_{\mathfrak m}\otimes_{F_{\mathfrak m}}F_{\mathfrak m}$
as a $B_j$-$B_j$-bimodule. For each maximal ideal $\mathfrak m$ of $B_j$,
the transposition $\tau_{B_j,V_j}\colon\Delta'(j)\to\Delta(j)$ induces
the following $F_{\mathfrak m}$-$A$-bimodule isomorphism.
\[
 \begin{aligned}
 \beta_{j,\mathfrak m}\colon F_{\mathfrak m}\otimes_{B_j}\Delta'(j)
 &\longrightarrow \Phi_i\bigl(\Delta(j)\otimes_{B_j}F_{\mathfrak m}\bigr),\\
 f\otimes(b\otimes v)&\longmapsto (v\otimes b)\otimes f .
 \end{aligned}
\]
Here $f\in F_{\mathfrak m}$, $b\in B_j$ and $v\in V_j$.
The left $F_{\mathfrak m}$-action on the target is given by multiplication
on the last tensor factor, using the commutativity of $F_{\mathfrak m}$.
The formula is balanced over $B_j$. Its right $A$-linearity follows from
the right action on $\Delta'(j)$ in Definition~\ref{def:affine-cellular}$(3)$.

Applying the refinement theorem in
\cite[Theorem~4]{GuayWilcox} to these composition series replaces the
coefficient algebras $B_j$ by their residue fields. The following proposition
describes the two tensor factors of each refined layer and their bimodule
structures, as needed to apply Lemma~\ref{lem:square}.

\begin{proposition}\label{prop:cell-chain-refinement}
Let $0=J_0\subsetneq J_1\subsetneq\cdots\subsetneq J_m=A$ be an affine cell
chain of an Artin $R$-algebra $A$ with an $R$-involution $i$.
Use the notation of Remark~\ref{rem:affine-cell-layers}$(1)$.
For each $j\in[m]$, choose a composition series of the regular left
$B_j$-module, and denote its length by $d_j$. Write the series as a chain of
ideals of $B_j$,
\[
 0=\mathfrak b_{j,0}\subsetneq\mathfrak b_{j,1}\subsetneq\cdots
 \subsetneq\mathfrak b_{j,d_j}=B_j.
\]
Set $\mathfrak m_{j,t}:=\ann_{B_j}\bigl(\mathfrak b_{j,t}/\mathfrak b_{j,t-1}\bigr)$ for $t\in[d_j]$.
This is a maximal ideal of $B_j$.

Then the given affine cell chain admits a refinement by two-sided ideals of $A$.
For each $j\in[m]$, the step $J_{j-1}\subsetneq J_j$ is refined to
\[
 J_{j-1}=J_{j,0}\subsetneq J_{j,1}\subsetneq\cdots\subsetneq J_{j,d_j}=J_j.
\]
For each $j\in[m]$ and $t\in[d_j]$, there is an $A$-$A$-bimodule isomorphism
\[
 J_{j,t}/J_{j,t-1}\cong
 \bigl(\Delta(j)\otimes_{B_j}F_{\mathfrak m_{j,t}}\bigr)
 \otimes_{F_{\mathfrak m_{j,t}}}
 \Phi_i\bigl(\Delta(j)\otimes_{B_j}F_{\mathfrak m_{j,t}}\bigr).
\]
\end{proposition}

\textbf{For the proof of Theorem~\ref{thm:cellular},} fix an $R$-involution
$i$ of $A$ and an affine cell chain $J_\bullet\colon
0=J_0\subsetneq\cdots\subsetneq J_m=A$ for $i$. Choose a refinement of
$J_\bullet$ as in Proposition~\ref{prop:cell-chain-refinement} and define the left $A$-module
\[
 T:=\bigoplus_{j=1}^{m}\bigoplus_{t=1}^{d_j}
 \Dual\!\left(\Phi_i\!\left(\Delta(j)\otimes_{B_j}F_{\mathfrak m_{j,t}}\right)\right).
\]

\begin{proof}[Proof of Theorem~\ref{thm:cellular}]
Let $S$ be a simple left $A$-module and put $\lambda:=\operatorname{lev}_{J_\bullet}(S)$. Then $J_{\lambda-1}S=0$ and $J_\lambda S=S$.
By duality $\Dual(S)$ is a simple right $A$-module with
$\Dual(S)J_{\lambda-1}=0$ and $\Dual(S)J_\lambda=\Dual(S)$.
Set $Y_S:=\Dual(S)\otimes_A(J_\lambda/J_{\lambda-1})$.
For $a\in J_\lambda$, write $\bar a:=a+J_{\lambda-1}$.
Multiplication induces an epimorphism $\mu\colon Y_S\twoheadrightarrow \Dual(S)$ of
right $A$-modules given by $(d\otimes\bar a)\mu:=da$ for $d\in \Dual(S)$ and $a\in J_\lambda$.
For $z\in Y_S$ and $a\in J_\lambda$, we have
\[
 za=((z)\mu)\otimes\bar a,
\]
since $(d\otimes\bar b)a=d\otimes\overline{ba}=db\otimes\bar a$
for $d\in \Dual(S)$ and $b\in J_\lambda$.
In particular, $\Ker(\mu)J_\lambda=0$.
Let $H$ be a right $A$-submodule of $Y_S$ with $(H)\mu\ne0$.
Since $\Dual(S)$ is a simple right $A$-module, $(H)\mu=\Dual(S)$.
Given $d\in\Dual(S)$, choose $h\in H$ with $(h)\mu=d$. Then
$d\otimes\bar a=ha\in H$ for every $a\in J_\lambda$.
Since such tensors generate $Y_S$, we have $H=Y_S$.
Thus every proper right $A$-submodule of $Y_S$ is contained in $\Ker(\mu)$.

The bimodule description of the $\lambda$th cell layer gives the following isomorphism of right $A$-modules.
\[
 Y_S\cong\bigl(\Dual(S)\otimes_A\Delta(\lambda)\bigr)
          \otimes_{B_\lambda}\Delta'(\lambda).
\]
Since $Y_S\ne0$, the right $B_\lambda$-module $\Dual(S)\otimes_A\Delta(\lambda)$ is nonzero.
This right $B_\lambda$-module has finite length over $R$, so it has a simple
right $B_\lambda$-module quotient.
Since $B_\lambda$ is commutative, this quotient is isomorphic as a right
$B_\lambda$-module to $F_{\mathfrak m}$ for some maximal ideal $\mathfrak m$ of $B_\lambda$.
Tensoring the quotient map with $\Delta'(\lambda)$ gives an epimorphism of right $A$-modules $q\colon Y_S\twoheadrightarrow W_S$ with $W_S:=F_{\mathfrak m}\otimes_{B_\lambda}\Delta'(\lambda)$.
Since $\Delta'(\lambda)$ is free of positive rank as a left $B_\lambda$-module,
$W_S\ne0$. Thus $\Ker(q)$ is a proper right $A$-submodule of $Y_S$, so $\Ker(q)\subseteq\Ker(\mu)$.
Hence there is an epimorphism $\pi\colon W_S\twoheadrightarrow \Dual(S)$ of right
$A$-modules with $q\pi=\mu$. Since $\Ker(\pi)=(\Ker(\mu))q$ and $\Ker(\mu)J_\lambda=0$,
we have $\Ker(\pi)J_\lambda=0$.

Dualizing and using the left $A$-module isomorphism $S\cong \Dual^2(S)$ gives
a short exact sequence of left $A$-modules
\begin{equation}\label{eq:cell-test-sequence}
 0\longrightarrow S\longrightarrow \Dual(W_S)\longrightarrow C_S\longrightarrow0
\end{equation}
with $C_S:=\Dual(\Ker(\pi))$. Since $\Ker(\pi)J_\lambda=0$, we have $J_\lambda C_S=0$.

The residue field $F_{\mathfrak m}$ is a simple quotient of the regular
left $B_\lambda$-module. Thus for some $t\in[d_\lambda]$ there is a left $B_\lambda$-module
isomorphism $\mathfrak b_{\lambda,t}/\mathfrak b_{\lambda,t-1}\cong F_{\mathfrak m}$.
Taking annihilators in $B_\lambda$ gives $\mathfrak m_{\lambda,t}=\mathfrak m$.
By Proposition~\ref{prop:cell-chain-refinement}, the right tensor factor
of $J_{\lambda,t}/J_{\lambda,t-1}$ is $\Phi_i(\Delta(\lambda)\otimes_{B_\lambda}F_{\mathfrak m})$.
The map $\beta_{\lambda,\mathfrak m}$ gives the $F_{\mathfrak m}$-$A$-bimodule isomorphism
\[
 W_S=F_{\mathfrak m}\otimes_{B_\lambda}\Delta'(\lambda)
 \cong \Phi_i\bigl(\Delta(\lambda)\otimes_{B_\lambda}F_{\mathfrak m}\bigr).
\]
Thus the middle term $\Dual(W_S)$ of \eqref{eq:cell-test-sequence} is isomorphic as a left
$A$-module to the summand of $T$ indexed by $(\lambda,t)$. In particular,
$\Dual(W_S)\in\add(T)$ as required by Lemma~\ref{lem:square}$(2)$.

Choose one representative of each isomorphism class of simple left $A$-modules.
For each representative $S$, put $w(S):=\operatorname{lev}_{J_\bullet}(S)$, with $[m]$ given its usual order.
Number the representatives $S_1,\ldots,S_s$ so that $w(S_1)\ge w(S_2)\ge\cdots\ge w(S_s)$.
For $k\in[s]$, set $E_k:=\Dual(W_{S_k})$ and $C_k:=C_{S_k}$.
If $[C_k:S_v]\ne0$, then $J_{w(S_k)}S_v=0$ since $J_{w(S_k)}C_k=0$.
Thus $w(S_v)>w(S_k)$, and our numbering gives $v<k$.
Let $h$ be the height of this family of short exact sequences, as defined by
\eqref{eq:heights} in Section~\ref{sec:criterion}.
Set $r:=|\Image(w)|$. Lemma~\ref{lem:height-properties}$(2)$ gives $h\le r-1$.
Since $w$ takes at most $s$ values in $[m]$, we have $r\le\min\{s,m\}$.
For each quotient $U\otimes_F W$ in Proposition~\ref{prop:cell-chain-refinement},
we have $W\cong\Phi_i(U)$ as right $A$-modules. Since $i^{-1}=i$,
Lemma~\ref{lem:square}$(2)$ gives $\Fd(A)\le 2h\le 2r-2$.
Finally, the $R$-involution $i$ induces an
$R$-algebra isomorphism $A\cong A\opp$, so $\Fd(A)=\Fd(A\opp)$.
\end{proof}

\begin{remark}\label{rem:chain-level-bound}
Let $J_\bullet\colon 0=J_0\subsetneq\cdots\subsetneq J_m=A$ be an affine cell
chain of an affine cellular Artin $R$-algebra $A$ with $s$ isomorphism
classes of simple left modules. Let $r$ be the number of distinct levels
$\operatorname{lev}_{J_\bullet}(S)$ of simple left $A$-modules $S$.
The proof of Theorem~\ref{thm:cellular} gives
\[
  \Fd(A)=\Fd(A\opp)\le 2r-2\le 2\min\{s,m\}-2.
\]
\end{remark}

We next compare the bound in Theorem~\ref{thm:cellular} with the bound for
left standardly stratified Artin algebras. Section~\ref{sec:sharpness-examples}
gives examples attaining both bounds. We first recall the definition of a
quasi-hereditary algebra \cite{ClineParshallScott,DlabRingel}.

\textbf{For the remainder of this section,} let $A$ be an Artin $R$-algebra
and let $s$ be the number of isomorphism classes of simple left $A$-modules.

\begin{definition}\label{def:quasi-hereditary}
A two-sided ideal $J$ of $A$ is a
\emph{heredity ideal} if $J^2=J$, $J\rad(A)J=0$, and $J$ is projective
as a left $A$-module. A chain of two-sided ideals
\[
 0=J_0\subsetneq J_1\subsetneq\cdots\subsetneq J_t=A
\]
is a \emph{heredity chain} of length $t$ if $J_j/J_{j-1}$ is a heredity
ideal of $A/J_{j-1}$ for every $j\in[t]$. The algebra $A$ is
\emph{quasi-hereditary} if it admits a heredity chain.
\end{definition}

We use the definition of a left standardly stratified algebra with respect to a
total order. Dlab formulated the condition over a field in terms of a
standard-module filtration of the regular module
\cite[Definition~2.3]{DlabRevisited},
independently of the formulation of Cline, Parshall and Scott using
stratifying systems \cite{CPSStratifyingEndomorphisms}.

\begin{definition}\label{def:left-standardly-stratified}
Fix a total order on the isomorphism
classes of simple left $A$-modules and number their representatives
$S_1,\ldots,S_s$ accordingly. Choose
pairwise orthogonal primitive idempotents $e_1,\ldots,e_s$ such that
$Ae_j$ is a projective cover of $S_j$ for $j\in[s]$. The ideals $J_0:=0$
and $J_j:=A(e_{s-j+1}+\cdots+e_s)A$ for $j\in[s]$ form the chain
\[
 0=J_0\subsetneq J_1\subsetneq\cdots\subsetneq J_s=A.
\]
The algebra $A$ is \emph{left standardly stratified} for this order if
$J_j/J_{j-1}$ is projective as a left $A/J_{j-1}$-module for every $j\in[s]$.
We call $A$ \emph{left standardly stratified} if this projectivity condition
holds for at least one total order on the isomorphism classes of simple left $A$-modules.
\end{definition}

\begin{remark}\label{rem:quasi-hereditary-and-standardly-stratified}
$(1)$ For the order fixed in Definition~\ref{def:left-standardly-stratified},
the standard left $A$-module indexed by $j\in[s]$ is $Ae_j/J_{s-j}e_j$
\cite[p.~96]{DlabRingelFiltrations}. The algebra $A$ is left standardly
stratified with respect to this order if and only if its regular left module
admits a filtration by standard left $A$-modules. 

$(2)$ The ideal $J_j/J_{j-1}$ of $A/J_{j-1}$ is idempotent. For the fixed order, the chain
is a heredity chain precisely when $A$ is left standardly stratified for
that order and
\[
 (J_j/J_{j-1})\rad(A/J_{j-1})(J_j/J_{j-1})=0
 \qquad\text{for every }j\in[s].
\]
A heredity chain can be refined to one of the above form with a primitive
idempotent generating each successive ideal
\cite[p.~190]{DlabHeredityMeasure}. Morita equivalence carries the refinement
from the basic algebra to $A$. Thus every quasi-hereditary Artin
algebra is left standardly stratified for a suitable total order.

$(3)$ A left standardly stratified Artin algebra $A$ is quasi-hereditary if
and only if $\gd(A)<\infty$ \cite[Proposition~2.8]{XiStratified}.
For finite-dimensional algebras over a field, see also
\cite[Theorem~2.4(i)--(ii)]{AHLUTilting}.
\end{remark}

For a finite-dimensional left standardly stratified algebra $A$ over a field,
\'Agoston, Happel, Luk\'acs and Unger proved that
$\max\{\fd(A),\fd(A\opp)\}\le 2s-2$ \cite[Theorems~2.1 and~3.1]{AHLU}.
For a left standardly stratified Artin algebra, applying the recollement
inequality in \cite[Theorem~1.1(2)(b)]{ChenXiRecollements}
successively to the layers of a standard stratification gives the bound below.
When $A$ is also affine cellular and $s\le m$, it agrees with the bound in
Theorem~\ref{thm:cellular}.

\begin{proposition}\label{prop:standardly-stratified}
If $A$ is left standardly stratified for a total order on the isomorphism
classes of its simple left modules, then
\[
 \max\{\Fd(A),\Fd(A\opp)\}\le 2s-2.
\]
\end{proposition}

\Needspace{8\baselineskip}
\section{Examples}\label{sec:sharpness-examples}

\textbf{Throughout this section,} $k$ denotes a field. Whenever we construct
an affine cell chain, we equip each coefficient algebra with its identity involution.

\subsection{Lengths of affine cell chains and extension of scalars}

We compare the lengths of cell chains, the minimum length of an affine cell chain,
and the number of isomorphism classes of simple left modules. We then
examine how residue fields affect cellularity over the base ring.

Every algebra in the two families of the first example admits an affine cell chain of length one.
In the first family, the lengths of the cell chains are unbounded. In the
second, the number of isomorphism classes of simple left modules is unbounded.

\begin{example}\label{ex:cell-chain-lengths}
$(1)$ For $N\ge1$, let $A:=k[x]/(x^N)$ with the identity $k$-involution.
The ideals $(x^{N-j})$, for $0\le j\le N$, form a cell chain in increasing order.
The chain $0\subsetneq A$ is an affine cell chain with $B_1:=A$.
Now consider any cell chain of $A$.
Since the ideals are linearly ordered, each cell layer is indecomposable as a left $A$-module.
As a left $A$-module, the $j$th layer is isomorphic to a direct sum of $\dim_k(\Delta(j))$ copies of $\Delta(j)$,
so $\dim_k(\Delta(j))=1$. Thus every cell chain has length $N$.

$(2)$ For a positive integer $u$, take $A:=k^u$ with the identity $k$-involution.
The affine cell chain $0\subsetneq A$ has $V_1:=k$ and $B_1:=A$, so $m=1$ and $s=u$.
\end{example}

The next algebra has exactly one isomorphism class of simple left modules.
The minimum length of an affine cell chain is two.

\begin{example}\label{ex:minimal-affine-chain}
Let $A:=k\langle x,y\rangle/(x,y)^3$ with the $k$-involution $i$ determined by
$(x)i=x$ and $(y)i=y$. Put $I:=(x,y)$, $J:=I^2$ and $V:=I/J$.
Since $I^3=0$ and $A/I\cong k$ as $k$-algebras, $A$ is local.
Multiplication gives an $A$-$A$-bimodule isomorphism $V\otimes_k V\cong J$,
and $(uv)i=vu$ for $u,v\in\{x,y\}$. The $k$-involution $i$ fixes the
complement $k1\oplus kx\oplus ky$ of $J$ pointwise. The quotient $A/J$ is
commutative, and the involution induced by $i$ is the identity.
Thus $0\subsetneq J\subsetneq A$ is an affine cell chain with $B_1:=k$ and $B_2:=A/J$.
An affine cell chain of length one would give a $k$-algebra isomorphism $A\cong M_d(B)$ for a commutative
$k$-algebra $B$ \cite[Proposition~3.5(4)]{CKLSAffine}. Since $A$ is local, $d=1$.
It would follow that $A$ is commutative, contrary to $xy\ne yx$.
\end{example}

\Needspace{8\baselineskip}
\textbf{For quiver algebras in this section,} $e_j$ denotes the image of the
path of length zero at vertex $j$.

The next example has $s=3$ and attains the bound $2m-2$ in
Theorem~\ref{thm:cellular} with $m=2$, the minimum length of an affine cell chain.

\begin{example}\label{ex:short-affine-chain}
Let $A:=kQ/(a_1b_1,a_2b_2)$, where $Q$ is the following quiver.
\[
 \begin{tikzcd}[column sep=17mm]
  \overset{1}{\bullet} \arrow[bend left=30]{r}[above]{b_1}
  & \overset{0}{\bullet} \arrow[bend left=30]{l}[below]{a_1}
    \arrow[bend left=30]{r}[above]{a_2}
  & \overset{2}{\bullet} \arrow[bend left=30]{l}[below]{b_2}
 \end{tikzcd}
\]
Then $A$ has three isomorphism classes of simple left modules. The $k$-involution $i$ fixes
$e_0,e_1,e_2$ and interchanges $a_j$ and $b_j$ for $j\in[2]$. Put $J:=Ae_0A$.
The products $uv$ with $u\in\{e_0,b_1,b_2\}$ and $v\in\{e_0,a_1,a_2\}$ form a $k$-basis
of $J$. Thus multiplication gives an $A$-$A$-bimodule isomorphism $Ae_0\otimes_k e_0A\cong J$,
with $(uv)i=((v)i)((u)i)$. The $k$-involution $i$ fixes the complement $ke_1\oplus ke_2$ of $J$
pointwise, and $A/J\cong k\times k$ as $k$-algebras. Hence $0\subsetneq J\subsetneq A$
is an affine cell chain of length $m=2$ with $B_1:=k$ and $B_2:=k\times k$.

Moreover, $\gd(A)=2$, and hence $\Fd(A)=2=2m-2$.
By Theorem~\ref{thm:cellular}, every affine cell chain of $A$ has at least
two layers. Thus the minimum length is two.
\end{example}

A finite-dimensional $k$-algebra $A$ is \emph{split over $k$} if
$A/\rad(A)$ is isomorphic as a $k$-algebra to a finite product of full matrix
algebras over $k$.

The following lemma shows how the split condition leads to a residue field
criterion for cellularity of commutative algebras.

\begin{lemma}\label{lem:split-cellular}
Let $A$ be a finite-dimensional $k$-algebra.

$(1)$ The algebra $A$ is split over $k$ if and only if $\End_A(S)\cong k$
as $k$-algebras for every simple left $A$-module $S$. In particular, every cellular
$k$-algebra is split over $k$.

$(2)$ Suppose that $A$ is commutative. The following conditions are equivalent.

$\quad(i)$ $A$ is split over $k$.

$\quad(ii)$ $A/\mathfrak m\cong k$ as $k$-algebras for every maximal ideal $\mathfrak m$ of $A$.

$\quad(iii)$ $A$ is cellular over $k$.

In this case, every composition series of the regular left $A$-module is a cell
chain for the identity $k$-involution.

$(3)$ If $A$ and $C$ are finite-dimensional split $k$-algebras, then
$A\otimes_k C$ is split over $k$, and the quotient maps induce a $k$-algebra isomorphism
\[
 (A\otimes_k C)/\rad(A\otimes_k C)\cong (A/\rad(A))\otimes_k(C/\rad(C)).
\]
\end{lemma}

\begin{proof}
\textup{(1)} The equivalence follows from the Artin--Wedderburn theorem applied to
$A/\rad(A)$. The simple left modules of a cellular $k$-algebra are absolutely
simple by \cite[Proposition~3.2(ii) and Theorem~3.4(i)]{GrahamLehrer}.

\textup{(2)} $(i)\Leftrightarrow(ii)$. As $\mathfrak m$ ranges over the maximal ideals of $A$,
the left $A$-modules $A/\mathfrak m$ form a complete set of representatives for the
isomorphism classes of simple left $A$-modules. For each maximal ideal
$\mathfrak m$ of $A$, we have $\End_A(A/\mathfrak m)\cong A/\mathfrak m$ as
$k$-algebras. The equivalence follows from $(1)$.

$(i)\Leftrightarrow(iii)$. For the identity $k$-involution,
$(i)\Rightarrow(iii)$ follows from \cite[Lemma~2]{MurraySplit}.
For the case of an algebraically closed field, see also
\cite[Proposition~3.5]{KoenigXiStructure}. The converse follows from $(1)$.
Under $(ii)$, each factor in any composition series of the regular left $A$-module
is a cell ideal of dimension one over $k$ in the corresponding quotient for the identity
$k$-involution, so the series is a cell chain.

\textup{(3)} Since $A/\rad(A)$ is separable over $k$, the radical formula
in \cite[Chapter~6, Exercise~14, p.~116]{DrozdKirichenko} gives the stated
$k$-algebra isomorphism. Since $(A/\rad(A))\otimes_k(C/\rad(C))$ is split
semisimple, $A\otimes_k C$ is split over $k$.
\end{proof}

The next example applies Lemma~\ref{lem:split-cellular}$(2)$ after reduction
to the residue field of the base ring.

\begin{example}\label{ex:affine-residue-field}
Let $R:=\mathbb Z/4\mathbb Z$ and consider the $R$-algebra $A:=R[t]/(t^2+t+1)$. For the identity
$R$-involution, $0\subsetneq A$ is an affine cell chain of length one with coefficient algebra $B_1:=A$.

If $A$ were cellular over $R$, then $A/2A$ would be cellular over
$\mathbb F_2$ by \cite[(1.8)]{GrahamLehrer}. Since $t^2+t+1$ is irreducible
over $\mathbb F_2$, we have $A/2A\cong\mathbb F_4$ as $\mathbb F_2$-algebras.
The residue field of $A/2A$ has degree two over $\mathbb F_2$, contradicting
Lemma~\ref{lem:split-cellular}$(2)$. Hence $A$ is not cellular over $R$.
\end{example}

In the preceding example, reduction modulo $2$ gives a residue field that is
a proper extension of $\mathbb F_2$. The next proposition gives a tensor product
construction in which the residue fields of a commutative coefficient
algebra determine cellularity, while the little and big finitistic dimensions are preserved.

\begin{proposition}\label{prop:affine-coefficients}
Let $C$ be a nonzero cellular $k$-algebra with a $k$-involution $i$.
Let $B$ be a nonzero finite-dimensional commutative $k$-algebra
and put $A:=B\otimes_k C$.

$(1)$ Let $0=L_0\subsetneq\cdots\subsetneq L_m=C$ be a cell chain of $C$ for the involution $i$.
For $0\le j\le m$, put $J_j:=B\otimes_k L_j$. Then
\[
  0=J_0\subsetneq J_1\subsetneq\cdots\subsetneq J_m=A
\]
is an affine cell chain of $A$ over $k$ for the $k$-involution $\identity_B\otimes i$,
with coefficient algebra $B$ at every layer.

$(2)$ We have $\fd(A)=\fd(C)$ and $\Fd(A)=\Fd(C)$.

$(3)$ The algebra $A$ is cellular over $k$ if and only if $B/\mathfrak m\cong k$
as $k$-algebras for every maximal ideal $\mathfrak m$ of $B$.
\end{proposition}

\begin{proof}
\textup{(1)} By Remark~\ref{rem:affine-cell-layers}$(2)$, $0\subsetneq B$
is an affine cell chain for the identity $k$-involution. Its tensor product with
the given cell chain of $C$ gives the stated affine cell chain of $A$
by \cite[Lemma~2.3]{CuiAffineYokonuma}.

\textup{(2)}
By Remark~\ref{rem:affine-cell-layers}$(2)$, $0\subsetneq B$ is an affine cell chain of length one.
Thus $\fd(B)=\Fd(B)=0$ by Theorem~\ref{thm:cellular}.
By \cite[Theorem~16]{ERZ}, we have $\Fd(A)=\Fd(B)+\Fd(C)=\Fd(C)$.
For the little finitistic dimension, let $M$ be a nonzero finitely
generated left $A$-module of finite projective dimension. The proof of
the same theorem \cite[p.~92]{ERZ}, applied with factors $B$ and $C$,
gives a left $B$-module $M'$ of finite projective dimension such that
\[
 \pd_A(M)=\pd_C(M)+\pd_B(M').
\]
Since $\Fd(B)=0$, we have $\pd_A(M)=\pd_C(M)$. The restriction of $M$
to $C$ is finitely generated because $A$ is free of finite rank as a left $C$-module.
Hence $\fd(A)\le\fd(C)$.

Conversely, let $N$ be a nonzero finitely generated left $C$-module
of finite projective dimension. The finitely generated left $A$-module
$B\otimes_k N$ has projective dimension at most $\pd_C(N)$, by tensoring
a projective resolution of $N$ with $B$ over $k$. Every projective left $A$-module remains projective on restriction to $C$.
As a left $C$-module, $B\otimes_k N$ is isomorphic to a direct sum of $\dim_k(B)$ copies of $N$.
Thus $\pd_C(N)\le\pd_A(B\otimes_k N)$.
Taking the supremum over $N$ gives $\fd(C)\le\fd(A)$.

\textup{(3)} Let $\mathfrak m$ be a maximal ideal of $B$ and put $F_{\mathfrak m}:=B/\mathfrak m$.
Since $F_{\mathfrak m}\otimes_k C\ne0$, it has a simple left $(F_{\mathfrak m}\otimes_k C)$-module $S$.
Via the canonical $k$-algebra epimorphism $A\twoheadrightarrow F_{\mathfrak m}\otimes_k C$,
$S$ is a simple left $A$-module. The central action of $F_{\mathfrak m}$ on $S$
induces a $k$-algebra monomorphism $F_{\mathfrak m}\hookrightarrow\End_A(S)$.
If $A$ is cellular over $k$, then $\End_A(S)\cong k$ as $k$-algebras by
Lemma~\ref{lem:split-cellular}$(1)$. Hence $[F_{\mathfrak m}:k]=1$.

Conversely, under the stated residue field condition, $B$ is cellular for
the identity $k$-involution by Lemma~\ref{lem:split-cellular}$(2)$. Thus $B\otimes_k C$ is cellular
over $k$ for $\identity_B\otimes i$ by \cite[\S3.2]{GeethaGoodman}.
\end{proof}

Let $C$ be a nonzero cellular $k$-algebra.
If $K/k$ is a proper finite field extension and $n\ge1$, then
$B:=K[z]/(z^n)$ has residue field $K$. By
Proposition~\ref{prop:affine-coefficients}$(1),(3)$, $B\otimes_k C$ is
affine cellular over $k$ and fails to be cellular over $k$.

\subsection{Algebras attaining the bound}

Taking $m$ to be the minimum length of an affine cell chain, we construct
algebras attaining the bound in Theorem~\ref{thm:cellular} for $s<m$,
$s=m$ and $s>m$. The lower bounds hold for every affine cell chain, regardless of the choice of involution.
The constructions starting from a doubled line quiver give examples with $m=s$ and $m=s+1$
whose big finitistic dimension is $2s-2$. The algebras $E_s$ and $A_s$
in Example~\ref{ex:sharp-cellular-family} also attain the bound in Proposition~\ref{prop:standardly-stratified}.

\begin{example}\label{ex:sharp-cellular-family}
Let $s$ be a positive integer.

$(1)$ Let $H_1:=k$. For $s\ge2$, let $Q_s$ be the doubled line quiver
\[
 \begin{tikzcd}[column sep=17mm]
  \overset{1}{\bullet} \arrow[bend left=30]{r}[above]{a_1}
  & \overset{2}{\bullet} \arrow[bend left=30]{l}[below]{b_1}
  &[-11mm] \cdots
  &[-11mm] \overset{s-1}{\bullet} \arrow[bend left=30]{r}[above]{a_{s-1}}
  & \overset{s}{\bullet} \arrow[bend left=30]{l}[below]{b_{s-1}}
 \end{tikzcd}
\]
and let $H_s$ be the quotient of $kQ_s$ by the ideal generated by all paths of
length two except the paths $a_jb_j$ for $1\le j\le s-1$. Then $H_s$ is a
quasi-hereditary cellular $k$-algebra with $s$ isomorphism classes of simple left modules
and a cell chain of length $s$. Moreover, $\gd(H_s)=2s-2$.
For $s=1$, set $e_1:=1$ in $H_1=k$.

$(2)$ Let $B_0:=k[z]/(z^2)$. The $k$-algebra $E_s:=H_s\otimes_k B_0$ is
left standardly stratified and cellular. It has $s$ isomorphism classes of
simple left modules and a cell chain of length $2s$. The minimum length
of an affine cell chain of $E_s$ is $s$.
Moreover,
\[
   \fd(E_s)=\Fd(E_s)=2s-2,\qquad \gd(E_s)=\infty .
\]

$(3)$ Let $K/k$ be a proper finite field extension. The $k$-algebra
$A_s:=(K[z]/(z^2))\otimes_k H_s$ is left standardly stratified and affine
cellular, but is not cellular over $k$. It has $s$ isomorphism classes of
simple left modules. The minimum length of an affine cell chain of $A_s$
over $k$ is $s$. Moreover,
\[
   \fd(A_s)=\Fd(A_s)=2s-2,\qquad \gd(A_s)=\infty .
\]

$(4)$ With $A_s$ as in $(3)$, let $\Gamma_s:=A_s\ltimes(A_s\otimes_k A_s)$
be the trivial extension of $A_s$ by $A_s\otimes_k A_s$ with its natural
$A_s$-$A_s$-bimodule structure. Then $\Gamma_s$ is affine cellular
over $k$ and is not cellular over $k$. It has $s$ isomorphism classes of simple
left modules. Moreover, $\fd(\Gamma_s)=\Fd(\Gamma_s)=2s-2$ and
$\gd(\Gamma_s)=\infty$. The minimum length of an affine cell chain is $s+1$.
\end{example}

\begin{proof}
\textup{(1)} For $s=1$, the algebra $H_1=k$ has the cell chain
$0\subsetneq k$ of length one and global dimension zero. Assume $s\ge2$.
Let $D_s$ be the quotient of the path algebra of $1\to\cdots\to s$ over $k$
by the ideal generated by all paths of length two. The sink-removal argument in
\cite[Example~1.6]{XiDuality} applies to the dual extension $H_s$ of $D_s$ over $k$.
Indeed, in each successive quotient $H$, the idempotent $e$ at the current sink
satisfies $eHe=ke$, and the path basis identifies multiplication
$He\otimes_k eH\to HeH$ as an $H$-$H$-bimodule isomorphism.
Thus the successive ideals are heredity ideals, so $H_s$ is quasi-hereditary.
We have $\gd(D_s)=s-1$, so $\gd(H_s)=2\gd(D_s)=2s-2$
by \cite[Theorem~2.5]{XiDual}.
The vertex idempotents form a complete set of primitive orthogonal idempotents
and $H_s/\rad(H_s)\cong k^s$ as $k$-algebras.
The $k$-involution interchanging $a_j$ and $b_j$ fixes each vertex idempotent,
so $H_s$ is cellular over $k$ by \cite[Corollary~4.2]{KoenigXiStructure}.
By \cite[Theorem~3.1(b),(d)]{KoenigXiQuasi}, any cell chain for this
$k$-involution is a heredity chain and thus has length $s$ by
Remark~\ref{rem:cell-chains}$(2)$.

\smallskip
\textup{(2)} Since $H_s$ is quasi-hereditary and $B_0$ is local,
$E_s$ is left standardly stratified by
\cite[\S2.1 and Proposition~35]{FriskMazorchuk}. The ideal $H_s\otimes_k(z)$
has square zero and the quotient is isomorphic to $H_s$ as a $k$-algebra.
Hence $E_s$ has $s$ isomorphism classes of simple left modules.
Since $B_0/(z)\cong k$ as $k$-algebras, Proposition~\ref{prop:affine-coefficients}$(2),(3)$
shows that $E_s$ is cellular over $k$ and that
$\fd(E_s)=\Fd(E_s)=\gd(H_s)=2s-2$.
By Proposition~\ref{prop:affine-coefficients}$(1)$, the cell chain in $(1)$
gives an affine cell chain of $E_s$. This chain has length $s$.
Theorem~\ref{thm:cellular} shows that no shorter affine cell chain exists.

The tensor product of the cell chain in $(1)$ with the cell chain
$0\subsetneq(z)\subsetneq B_0$ gives a cell chain of $E_s$ of length $2s$
\cite[\S3.2]{GeethaGoodman}. Finally, $\gd(E_s)\ge\gd(B_0)=\infty$ by
\cite[Proposition~10(2)]{ERZ}.

\smallskip
\textup{(3)} The $K$-algebra $K\otimes_k H_s$ has the quiver and
relations of $(1)$ over $K$. Hence $A_s$ is isomorphic as a $K$-algebra to
the algebra in $(2)$ constructed over $K$. It follows from part $(2)$, applied over $K$, that $A_s$
is left standardly stratified, has $s$ isomorphism classes of simple left modules,
and satisfies $\fd(A_s)=\Fd(A_s)=2s-2$ and $\gd(A_s)=\infty$.
By Proposition~\ref{prop:affine-coefficients}$(1)$, the cell chain in $(1)$
gives an affine cell chain of $A_s$ over $k$ of length $s$.
By Theorem~\ref{thm:cellular}, every such chain has length at least $s$.
Since $K[z]/(z^2)$ has residue field $K$ and
$[K:k]\ge2$, Proposition~\ref{prop:affine-coefficients}$(3)$ shows that
$A_s$ is not cellular over $k$.

\smallskip
\textup{(4)} The multiplication in $\Gamma_s$ is
$(a,u)(b,v)=(ab,av+ub)$ for $a,b\in A_s$ and $u,v\in A_s\otimes_k A_s$.
Let $i$ be the $k$-involution of $A_s$ that acts as the identity on the factor $K[z]/(z^2)$
and interchanges $a_j$ and $b_j$ on the factor $H_s$ for $1\le j\le s-1$.
For $s=1$, it acts as the identity on $H_1=k$.
Define the $k$-algebra epimorphism $\pi$ and the $k$-linear maps $\tau$ and $\widetilde i$ by
\[
 \begin{aligned}
  \pi &\colon \Gamma_s\twoheadrightarrow A_s,
    & (a,u)&\longmapsto a,\\
  \tau &\colon A_s\otimes_k A_s\longrightarrow A_s\otimes_k A_s,
    & x\otimes_k y&\longmapsto (y)i\otimes_k(x)i,
  \widetilde i &\colon \Gamma_s\longrightarrow\Gamma_s,
    & (a,u)&\longmapsto \bigl((a)i,(u)\tau\bigr).
 \end{aligned}
\]
The multiplication formula shows that $\widetilde i$ reverses products.
Since $i$ and $\tau$ square to the identity, $\widetilde i$ is a
$k$-involution of $\Gamma_s$. It stabilizes $\{0\}\times(A_s\otimes_k A_s)$ and induces
$i$ on the quotient via $\pi$.

In Definition~\ref{def:affine-cellular}, take $B=k$, $\sigma=\identity_k$
and $V=A_s$. For $(a,u)\in\Gamma_s$ and $x,y\in A_s$, the left
$\Gamma_s$-module structure of $\Delta$ and the right $\Gamma_s$-module
structure of $\Delta'$ are given by
\[
 (a,u)\cdot(x\otimes_k 1)=ax\otimes_k 1,\qquad
 (1\otimes_k y)\cdot(a,u)=1\otimes_k\bigl(((a)i)y\bigr).
\]
The map
\[
 \alpha\colon \{0\}\times(A_s\otimes_k A_s)\longrightarrow\Delta\otimes_k\Delta',
 \qquad (0,x\otimes_k y)\longmapsto (x\otimes_k 1)\otimes_k(1\otimes_k(y)i)
\]
is a $\Gamma_s$-$\Gamma_s$-bimodule isomorphism that intertwines the restriction
of $\widetilde i$ to $\{0\}\times(A_s\otimes_k A_s)$ with the map $\theta$ in Definition~\ref{def:affine-cellular}$(3)$
with $B=k$ and $\sigma=\identity_k$.
Hence $\{0\}\times(A_s\otimes_k A_s)$ is a cell ideal of $(\Gamma_s,\widetilde i)$.
The affine cell chain of $A_s$ in $(3)$ has length $s$ for the $k$-involution
$i$. Taking the inverse image of each ideal under $\pi$ and adjoining $0$
at the beginning gives an affine cell chain of length $s+1$ by the
$\widetilde i$-stable decomposition
$\Gamma_s=\bigl(\{0\}\times(A_s\otimes_k A_s)\bigr)\oplus(A_s\times\{0\})$ as $k$-vector spaces.

Since $\Ker(\pi)=\{0\}\times(A_s\otimes_k A_s)$ has square zero, we have
$\rad(\Gamma_s)=\rad(A_s)\times(A_s\otimes_k A_s)$. By $(1)$ and $(3)$,
$A_s/\rad(A_s)\cong K^s$ as $K$-algebras. Hence $\pi$ induces a
$k$-algebra isomorphism $\Gamma_s/\rad(\Gamma_s)\cong K^s$ under which
the image of $(1\otimes_k e_j,0)$ is the $j$th coordinate idempotent for each $j\in[s]$.
Thus $\Gamma_s$ has $s$ isomorphism classes of simple left modules,
and the endomorphism algebra of each simple left module is isomorphic
to $K$ as a $k$-algebra. Since $[K:k]>1$, $\Gamma_s$ cannot be cellular
over $k$ by Lemma~\ref{lem:split-cellular}$(1)$.
For the projective dimensions of induced modules over a trivial extension,
see \cite[Chapter~IV]{FossumGriffithReiten}. Here $\Gamma_s$ is free both
as a left and as a right $A_s$-module, so induction and restriction both
preserve projective resolutions. As $A_s$-$A_s$-bimodules we have
$\Gamma_s=(A_s\times\{0\})\oplus\bigl(\{0\}\times(A_s\otimes_k A_s)\bigr)$.
Thus each left $A_s$-module $N$ is a direct summand of the restriction of
$\Gamma_s\otimes_{A_s}N$, and
$\pd_{\Gamma_s}(\Gamma_s\otimes_{A_s}N)=\pd_{A_s}(N)$.
Induction preserves finite generation. Together with $(3)$ and
Theorem~\ref{thm:cellular}, this gives
\[
  2s-2=\fd(A_s)\le\fd(\Gamma_s)\le\Fd(\Gamma_s)\le2s-2.
\]
The same equality of projective dimensions gives $\gd(\Gamma_s)\ge\gd(A_s)=\infty$.

Fix an arbitrary affine cell chain
$J_\bullet\colon 0=J_0\subsetneq J_1\subsetneq\cdots\subsetneq J_m=\Gamma_s$.
The pairs $(1\otimes_k e_j,0)$, for $j\in[s]$, form a complete set of primitive
orthogonal idempotents of $\Gamma_s$.
We claim that $J_1\subseteq\rad(\Gamma_s)$.
Suppose to the contrary that $J_1\not\subseteq\rad(\Gamma_s)$.
Choose $x\in J_1$ whose image in $K^s$ has nonzero $j$th coordinate for some $j\in[s]$.
The corner algebra $(1\otimes_k e_j,0)\Gamma_s(1\otimes_k e_j,0)$
modulo its nilpotent ideal $(1\otimes_k e_j,0)\rad(\Gamma_s)(1\otimes_k e_j,0)$
is isomorphic to $K$ as a $k$-algebra. The image of
$(1\otimes_k e_j,0)x(1\otimes_k e_j,0)$ in this quotient is the $j$th coordinate of the image of $x$.
This element of $J_1$ is therefore invertible in the corner algebra. Multiplication
by its inverse shows that the identity $(1\otimes_k e_j,0)$ of the corner belongs to $J_1$.

Restricting the first-layer bimodule isomorphism to the corner gives the following
isomorphisms of bimodules over $(1\otimes_k e_j,0)\Gamma_s(1\otimes_k e_j,0)$ on both sides.
\[
\begin{aligned}
 (1\otimes_k e_j,0)\Gamma_s(1\otimes_k e_j,0)
 &\cong (1\otimes_k e_j,0)\Delta(1)\otimes_{B_1}\Delta'(1)(1\otimes_k e_j,0)\\
 &\cong \bigoplus_C U_C\otimes_C W_C .
\end{aligned}
\]
Here $C$ ranges over the local factors of $B_1$, and $U_C$ and $W_C$ are the
components of $(1\otimes_k e_j,0)\Delta(1)$ and $\Delta'(1)(1\otimes_k e_j,0)$, respectively.
They are free of finite rank as right and left $C$-modules, respectively, because
they are direct summands of free $C$-modules of finite rank and $C$ is local.
The corner algebra is local, so its left and right regular modules are indecomposable.
Consequently, exactly one summand $U_C\otimes_C W_C$ is nonzero. Let $C$ denote
the corresponding local factor. As a left module over the corner algebra, this
summand is a direct sum of $\rank_C(W_C)$ copies of $U_C$, so $\rank_C(W_C)=1$.
The same argument for the right regular module gives $\rank_C(U_C)=1$.
Transport the $C$-module structure on $U_C\otimes_C W_C$ to
$(1\otimes_k e_j,0)\Gamma_s(1\otimes_k e_j,0)$ along the displayed bimodule isomorphism.
The corner algebra is then free of rank one as a $C$-module, so its algebra of
$C$-linear endomorphisms is commutative. For each $a$ in the corner algebra, left
multiplication by $a$ is $C$-linear because $a$ acts on the first tensor factor and the
action of $C$ can be computed on the second. Thus all left multiplication maps
commute. Evaluating their composites at $(1\otimes_k e_j,0)$ shows that the corner algebra is commutative.

For $\lambda\in K\setminus k$, both $(\lambda\otimes_k e_j,0)$ and
$\bigl(0,(1\otimes_k e_j)\otimes_k(1\otimes_k e_j)\bigr)$ belong to this corner algebra. Their products in the two orders are
\[
\begin{aligned}
 &(\lambda\otimes_k e_j,0)\bigl(0,(1\otimes_k e_j)\otimes_k(1\otimes_k e_j)\bigr)
   =\bigl(0,(\lambda\otimes_k e_j)\otimes_k(1\otimes_k e_j)\bigr),\\
 &\bigl(0,(1\otimes_k e_j)\otimes_k(1\otimes_k e_j)\bigr)(\lambda\otimes_k e_j,0)
   =\bigl(0,(1\otimes_k e_j)\otimes_k(\lambda\otimes_k e_j)\bigr).
\end{aligned}
\]
These products are distinct because $1\otimes_k e_j$ and $\lambda\otimes_k e_j$ are linearly independent over $k$ in $A_s$.
This contradiction shows that $J_1\subseteq\rad(\Gamma_s)$.
Therefore $J_1$ annihilates every simple left $\Gamma_s$-module and all
levels $\operatorname{lev}_{J_\bullet}(S)$ lie in $\{2,\ldots,m\}$. Thus at most
$m-1$ distinct levels occur, and Remark~\ref{rem:chain-level-bound} gives
$2s-2=\Fd(\Gamma_s)\le 2(m-1)-2$,
so $m\ge s+1$.
\end{proof}

\begin{remark}\label{rem:one-layer-affine-cellular}
Suppose that a connected affine cellular Artin $R$-algebra $A$ admits an affine
cell chain of length one. Then $A$ has exactly one isomorphism class of simple
left modules. Thus $m\ge2$ is necessary in Example~\ref{ex:sharp-chain-length}
for a connected algebra with $m<s$.

By \cite[Proposition~3.5(4)]{CKLSAffine}, there is an $R$-algebra isomorphism
$A\cong M_d(B)$ for a commutative Artin $R$-algebra $B$.
Since $A$ is connected, $B$ is local. Thus $B$ has a unique simple
left module up to isomorphism, and so does $A$ by Morita equivalence.
\end{remark}

\Needspace{9\baselineskip}
For all integers $m,s$ with $2\le m<s$, the next example gives connected algebras
attaining the bound $2m-2$ with $m$ equal to the minimum length of an
affine cell chain.

\begin{example}\label{ex:sharp-chain-length}
Fix integers $2\le m<s$ and a finite field extension $K/k$.

$(1)$ Define $\Lambda_{m,s}:=KQ/I$, where the quiver $Q$ below has vertex
set $[s]$ and arrow set $\{a_j,b_j\mid j\in[s]\setminus\{m-1\}\}$.
When $m=2$, only the right-hand part of the diagram occurs, with arrows $a_u:u\to1$ and $b_u:1\to u$ for $2\le u\le s$.
\[
 \begin{tikzcd}[column sep=14mm,row sep=8mm]
  & &[-9mm] &[-9mm] & &
    \overset{m}{\bullet} \arrow[bend left=14]{dl}[below right]{a_m}\\
  \overset{1}{\bullet} \arrow[bend left=26]{r}[above]{b_1}
  & \overset{2}{\bullet} \arrow[bend left=26]{l}[below]{a_1}
  &[-9mm] \cdots
  &[-9mm] \overset{m-2}{\bullet} \arrow[bend left=26]{r}[above]{b_{m-2}}
  & \overset{\mkern 3mu m-1\mkern 3mu}{\bullet}
    \arrow[bend left=26]{l}[below]{a_{m-2}}
    \arrow[bend left=14]{ur}[above left]{b_m}
    \arrow[bend left=14]{dr}[above right]{b_s}
  & \vdots\\
  & &[-9mm] &[-9mm] & &
    \underset{s}{\bullet} \arrow[bend left=14]{ul}[below left]{a_s}
 \end{tikzcd}
\]
Denote by $Q_2$ the set of paths of length two in $Q$. The defining ideal is
\[
 I=\bigl\langle Q_2\setminus
    \bigl(\{a_jb_j\mid 1\le j\le m-2\}\cup\{a_ub_v\mid m\le u,v\le s\}\bigr)
    \bigr\rangle .
\]
Then $\Lambda_{m,s}$ is a connected quasi-hereditary cellular $K$-algebra
with $s$ isomorphism classes of simple left modules and a cell chain of length
$s$. Moreover, $\gd(\Lambda_{m,s})=2m-2$.

$(2)$ The algebra $\Lambda_{m,s}$ is a quasi-hereditary affine cellular
$k$-algebra, and the minimum length of an affine cell chain over $k$ is $m$.
It is cellular over $k$ precisely when $K=k$, in which case it has a cell chain of
length $s$. Moreover,
\[
 \fd(\Lambda_{m,s})=\Fd(\Lambda_{m,s})=\gd(\Lambda_{m,s})=2m-2.
\]

$(3)$ Let $B:=K[z]/(z^2)$ and $A_{m,s}:=B\otimes_K\Lambda_{m,s}$. Then the
$k$-algebra $A_{m,s}$ is connected, left standardly stratified and affine
cellular. It has $s$ isomorphism classes of simple left modules, and the minimum
length of an affine cell chain over $k$ is $m$. If $K/k$ is proper, then $A_{m,s}$ is not
cellular over $k$. Moreover,
\[
 \fd(A_{m,s})=\Fd(A_{m,s})=2m-2,\qquad \gd(A_{m,s})=\infty .
\]
\end{example}

\begin{proof}
\textup{(1)}
Let $J$ be the ideal of $\Lambda_{m,s}$ generated by the images of
the arrows. Then $J^3=0$ and $\Lambda_{m,s}/J\cong K^s$ as $K$-algebras.
Thus $J$ is the radical and $\Lambda_{m,s}$ has $s$ isomorphism classes of simple left modules.
Since the quiver is connected and each arrow has nonzero image in $J/J^2$,
$\Lambda_{m,s}$ is connected.

Write $Q^+$ for the subquiver on all vertices with arrows $a_v$, and let
$D_{m,s}$ be the quotient of the path algebra $KQ^+$ by the ideal generated
by all paths of length two. Then $\gd(D_{m,s})=m-1$. The defining relations make
$\Lambda_{m,s}$ the dual extension of $D_{m,s}$ in the sense of
\cite[\S~1.7]{XiDual}. By \cite[Theorem~2.5]{XiDual},
$\gd(\Lambda_{m,s})=2m-2$.

The $K$-involution $i$ interchanging each pair $a_v,b_v$ fixes each $e_j$.
Set $J_0:=0$ and $J_j:=\Lambda_{m,s}(e_1+\cdots+e_j)\Lambda_{m,s}$ for
$j\in[s]$. For each $j\in[s]$, vertex $j$ is a sink in the subquiver of $Q^+$
obtained by deleting vertices $1,\ldots,j-1$. At each sink the surviving paths
through that vertex form a basis of the ideal it generates, exactly as in
Example~\ref{ex:sharp-cellular-family}$(1)$. Thus the argument of
\cite[Example~1.6, p.~204]{XiDuality} gives the heredity chain
\[
 0=J_0\subsetneq J_1\subsetneq\cdots\subsetneq J_s=\Lambda_{m,s}.
\]
The displayed chain is therefore a cell chain of length $s$ over $K$ by
\cite[Corollary~4.2]{KoenigXiStructure}.
Every cell chain of $\Lambda_{m,s}$ for this involution is a heredity chain by
\cite[Theorem~3.1(b),(d)]{KoenigXiQuasi} and hence has length $s$ by
Remark~\ref{rem:cell-chains}$(2)$.

\smallskip
\textup{(2)} When $\Lambda_{m,s}$ is regarded as a $k$-algebra by restriction of scalars,
the same chain of ideals remains a heredity chain because the heredity ideal condition
depends only on the ring structure. Write $C$ for the $k$-algebra given by the quiver and
relations in $(1)$, with the $k$-involution interchanging $a_v$ and $b_v$.
Extension of scalars gives a $K$-algebra isomorphism
$\Lambda_{m,s}\cong K\otimes_k C$. Let $L_0:=0$ and, for $j\in[s]$, let $L_j$ be
the ideal of $C$ generated by the vertex idempotents at $1,\ldots,j$.
By part $(1)$ over $k$, these ideals form a cell chain.

Since $C/L_{m-1}\cong k^{s-m+1}$ as $k$-algebras with the identity $k$-involution,
$0=L_0\subsetneq\cdots\subsetneq L_{m-1}\subsetneq C$ is an affine cell
chain of $C$ by Remark~\ref{rem:affine-cell-layers}$(2)$. By
\cite[Lemma~2.3]{CuiAffineYokonuma}, the tensor product of this chain
with the affine cell chain $0\subsetneq K$ over $k$ gives an affine
cell chain of $\Lambda_{m,s}$ of length $m$.

Since $\gd(\Lambda_{m,s})=2m-2$, we have $\fd(\Lambda_{m,s})=\Fd(\Lambda_{m,s})=2m-2$. By Theorem~\ref{thm:cellular},
every affine cell chain of $\Lambda_{m,s}$ has length at least $m$.
By Proposition~\ref{prop:affine-coefficients}$(3)$,
$\Lambda_{m,s}$ is cellular over $k$ precisely when $K=k$. In that case,
part $(1)$ supplies a cell chain of length $s$.

\smallskip
\textup{(3)} Since $\Lambda_{m,s}$ is quasi-hereditary and $B$ is local,
$A_{m,s}$ is left standardly stratified by
\cite[\S2.1 and Proposition~35]{FriskMazorchuk}.

The $K$-algebra isomorphism in $(2)$ gives a $B$-algebra isomorphism
$A_{m,s}\cong B\otimes_k C$. Thus tensoring the affine cell chain
$0\subsetneq B$ over $k$ with the affine cell chain of $C$ from $(2)$ gives
an affine cell chain of $A_{m,s}$ of length $m$ by
\cite[Lemma~2.3]{CuiAffineYokonuma}.
The algebra $\Lambda_{m,s}$ is cellular over $K$. Applying
Proposition~\ref{prop:affine-coefficients}$(2)$ over $K$ and using the dimension formula
in part $(2)$ of this example, we obtain $\fd(A_{m,s})=\Fd(A_{m,s})=2m-2$.
Theorem~\ref{thm:cellular} gives a lower bound of $m$ for the length of every
affine cell chain of $A_{m,s}$, so the chain constructed above has minimum length.
Apply Proposition~\ref{prop:affine-coefficients}$(3)$ over $k$ to the $k$-algebra isomorphism $A_{m,s}\cong B\otimes_k C$.
The residue field $B/(z)$ is isomorphic to $K$ as a $k$-algebra, so $A_{m,s}$ is not cellular over $k$ when $K/k$ is proper.

The quotient of $A_{m,s}$ by the square-zero ideal
$(z)\otimes_K\Lambda_{m,s}$ is isomorphic to $\Lambda_{m,s}$ as a $K$-algebra. This ideal
annihilates every simple left $A_{m,s}$-module, so $(1)$ gives $s$
isomorphism classes of simple left $A_{m,s}$-modules. Since $\Lambda_{m,s}$
is connected by $(1)$, each central idempotent $e$ of $A_{m,s}$ has image
$0$ or $1$ in the quotient. Thus either $e$ or $1-e$ lies in the
square-zero ideal. An idempotent in this ideal is zero, so $e$ is $0$
or $1$. Hence $A_{m,s}$ is connected.

Finally, $\gd(A_{m,s})\ge\gd(B)=\infty$ by
\cite[Proposition~10(2)]{ERZ}.
\end{proof}

\section*{Declaration of AI assistance}
\addcontentsline{toc}{section}{Declaration of AI assistance}
We began by studying the little finitistic dimension of cellular algebras.
For affine cellular Artin algebras, we asked how the length of an affine
cell chain and the number of isomorphism classes of simple modules bound
the big finitistic dimension, and whether this bound can be attained.
ChatGPT (OpenAI) generated arguments that we used in developing the proofs
and helped us examine individual steps and draft the manuscript.

We sought to make the results as sharp as we could, with particular
attention to the upper bound on the big finitistic dimension.
We carefully checked every proof in the manuscript.
We revised the exposition to make the paper easier to read and clarified
how the steps in each proof fit together. We take responsibility for the
results, proofs, and references in the final manuscript.

\end{document}